\documentclass[a4paper,11pt]{article}
\usepackage[margin=1.2in]{geometry}
\usepackage{amsmath,amssymb,amsthm}
\usepackage{microtype}
\usepackage{tikz}
\usepackage{enumitem}
\usepackage{xcolor,hyperref}

\allowdisplaybreaks[2]
\setlist[enumerate]{topsep=3pt,itemsep=2pt,parsep=0pt}

\newtheorem{theorem}{Theorem}[section]
\newtheorem{lemma}[theorem]{Lemma}
\newtheorem{proposition}[theorem]{Proposition}
\newtheorem{corollary}[theorem]{Corollary}

\theoremstyle{definition}
\newtheorem{definition}[theorem]{Definition}

\newcommand{\G}{\mathcal{G}}
\newcommand{\calH}{\mathcal{H}}
\newcommand{\src}{\mathsf{s}}
\newcommand{\tgt}{\mathsf{t}}
\newcommand{\unit}{\mathsf{1}}
\newcommand{\mult}{\mathsf{m}}
\newcommand{\inverse}{\mathsf{i}}

\newcommand{\calL}{\mathcal{L}}
\newcommand{\calD}{\mathcal{D}}
\newcommand{\calT}{\mathcal{T}}
\newcommand{\calI}{\mathcal{I}}
\newcommand{\calW}{\mathcal{W}}
\newcommand{\calU}{\mathcal{U}}

\newcommand{\dd}{\mathrm{d}}
\newcommand{\id}{\mathrm{id}}
\newcommand{\pr}{\mathrm{pr}}
\newcommand{\R}{\mathbb{R}}
\newcommand{\Lie}{\operatorname{Lie}}
\newcommand{\GL}{\operatorname{GL}}

\title{Local integration of Banach-Lie algebroids}
\author{A. G. Shaltut}
\date{}

\begin{document}
\maketitle
\begin{abstract}
We show that a Banach-Lie algebroid over a paracompact Banach manifold
admits an integration by a local Banach-Lie groupoid if and only if it
is first-order. Every morphism between the Lie algebroids of two local
Banach-Lie groupoids integrates to a unique germ of a local groupoid
morphism along the unit section, provided the source groupoid has
paracompact base. Thus differentiation gives an equivalence between
the category of local Banach-Lie groupoids with morphism germs along
the unit sections and the category of first-order Banach-Lie algebroids,
both over paracompact Banach manifolds. We construct realization forms
by solving operator-valued differential equations in bundle
trivializations and glue the coordinate integrations using locally
finite open covers. The construction requires only topological
paracompactness of the base and yields a Hausdorff local Banach-Lie
groupoid satisfying strong associativity.
\end{abstract}



\section{Introduction}\label{s1:sec:intro}

Crainic and Fernandes~\cite[Theorem~4.1]{CF03} characterized the global
integrability of finite-dimensional Lie algebroids. Their proof of
local integrability~\cite[Corollary~5.1]{CF03} uses a transversal to the
$A$-homotopy foliation of the space of $A$-paths.
Cabrera, M\u{a}rcu\c{t}, and Salazar~\cite[Theorems~1.1, 2.4 and~3.8]{CMS20}
gave a direct construction of local integrations from a Lie algebroid
spray, proved local Lie II using tubular structures along the unit
sections, and established the corresponding equivalence of categories.

Anastasiei~\cite[Definition~3.1]{Ana11} defines Banach-Lie algebroids
using Lie brackets on global sections. Belti\c{t}\u{a}, Goli\'nski,
Jakimowicz, and Pelletier~\cite[Definition~4.7]{BGJP19} require the
bracket to be localizable. In the convenient setting, Cabau and
Pelletier~\cite[Definitions~3 and~6]{CP20} require a sheaf of Lie
brackets with first-jet dependence.

Here a Banach-Lie algebroid is an anchored Banach vector bundle equipped
with a sheaf of Lie brackets satisfying the Leibniz rule.
Following~\cite[Definition~2.1]{Sha26}, we call such an algebroid
\emph{first-order} if its bracket has the local expression of
Definition~\ref{s2:def:algebroid}, understood as an identity over the
sheaf of sections. The anchor determines the derivative
terms. The remaining term is a field of bounded alternating bilinear
maps on the typical fiber with values in that fiber, smooth in the
operator norm. For a bundle of finite rank, expansion in a local frame
gives this expression directly from the Leibniz rule. For general Banach
fibers, even smooth dependence of the bracket on first jets does not
imply the first-order condition~\cite[Section~2.1]{Sha26}.

Belti\c{t}\u{a}, Goli\'nski, Jakimowicz, and Pelletier showed that the
Lie algebroid bracket of a Banach-Lie groupoid is localizable
\cite[Theorem~4.19]{BGJP19}.
Proposition~\ref{s2:prop:LieFunctor} shows that the Lie algebroid of
any local Banach-Lie groupoid is first-order. By a local integration of
an algebroid $A\to M$ we mean a local Banach-Lie groupoid over $M$
whose Lie algebroid is identified with $A$ by a smooth vector bundle
isomorphism over $\id_M$ preserving the anchor and the brackets of
local sections. We prove that, over a paracompact base, such an
integration exists precisely for first-order algebroids.

The present paper continues the study of first-order locally convex
Lie algebroids begun in~\cite{Sha26}. Theorem~4.7 of that paper
gives a global Lie II theorem with Banach target.
Independently, Pelletier and Schmeding~\cite{PS26} have developed
analytic and geometric tools for integrating Banach-Lie algebroids
by means of sprays. Under the hypotheses of their Theorems~A- C,
they construct parameter-dependent extensions of sections along
admissible paths and study complete lifts and their fiberwise linear
evolutions. Their homotopy theorem (which assumes in particular
that the base is smoothly paracompact) characterizes algebroid
homotopies both by Lie algebroid morphisms $T([0,1]^2)\to A$
and by a transport equation.
They leave the construction of a realization form and the resulting
local integration to subsequent work. Our construction uses
operator-valued differential equations in bundle trivializations
and is independent of these extension and transport results.

Passing from a coordinate integration to an integration over the
entire base requires some care. In finite dimensions one can use
smooth partitions of unity to construct global sprays and tubular
neighborhoods. Topological paracompactness of a Banach manifold
does not ensure the existence of such partitions. We work in bundle
trivializations and source-adapted charts and use paracompactness
only to glue the local constructions along the unit section and
to choose their domains.

In each trivialization, we adapt the spray construction of
\cite[Section~3]{CMS20} and the realization-form method of
\cite[Section~3]{Yud16}. In~\cite[Section~3.2]{CMS20}, the realization
form is constructed using
the flow of a section of a pullback Lie algebroid. Here we obtain the
form by solving a linear operator-valued differential equation. We
derive the Maurer-Cartan equation directly from the anchor and Jacobi
identities. For local Lie II, we reconstruct morphisms in
source-adapted charts and use uniqueness to glue the local
representatives. Local Lie II also gives comparison maps between
coordinate integrations and a cocycle identity for their germs.
For a locally finite cover only finitely many identities have to
hold near any given unit. We impose them on a common neighborhood
of that unit and use the comparison maps to construct
an atlas on an open subset of a quotient space. A further shrinking
gives a Hausdorff local Banach-Lie groupoid over the entire base, with
inversion defined on all arrows and strongly associative multiplication.

Throughout the paper, a manifold means a Hausdorff smooth manifold
modeled on a real Banach space, unless otherwise stated. Our first
main result is the local Lie III theorem.

\begin{theorem}\label{s1:thm:intro-main}
Let $A\to M$ be a first-order Banach-Lie algebroid over a paracompact
manifold $M$. Then there exists a local Banach-Lie groupoid
$W\rightrightarrows M$, together with a Lie algebroid isomorphism
$\Lie(W)\simeq A$ over $\id_M$.
\end{theorem}

For local Lie II, only the base of the source groupoid needs to be
paracompact.

\begin{theorem}\label{s1:thm:lie-ii}
Let $\G\rightrightarrows M$ and $\calH\rightrightarrows N$ be local
Banach-Lie groupoids, with $M$ paracompact. Every Lie algebroid
morphism $\phi\colon\Lie(\G)\to\Lie(\calH)$ over a smooth map
$f\colon M\to N$ integrates to a unique germ along the unit section of a
local groupoid morphism over $f$.
\end{theorem}

\begin{samepage}
\begin{corollary}\label{s1:cor:equiv}
Let $\mathsf{LocLieGpd}_{\mathrm{Ban,pc}}$ denote the category of
local Banach-Lie groupoids with morphism germs along the unit sections,
and let $\mathsf{LieAlgd}^{\mathrm{fo}}_{\mathrm{Ban,pc}}$ denote the
category of first-order Banach-Lie algebroids, both over paracompact
manifolds. Then the differentiation functor
\[
\Lie\colon\mathsf{LocLieGpd}_{\mathrm{Ban,pc}}
\to\mathsf{LieAlgd}^{\mathrm{fo}}_{\mathrm{Ban,pc}}
\]
is an equivalence of categories.
\end{corollary}
\end{samepage}

Proposition~\ref{s2:prop:LieFunctor} and the local Lie III theorem
give the required characterization.

\begin{corollary}
\label{s1:cor:integrability}
Let $A\to M$ be a Banach-Lie algebroid over a paracompact manifold $M$.
Then $A$ is first-order if and only if there exists a local Banach-Lie
groupoid $W\rightrightarrows M$ and a smooth vector bundle isomorphism
$\Lie(W)\simeq A$ over $\id_M$ preserving the anchor and bracket.
\end{corollary}

In contrast to the finite-dimensional case, a Banach-Lie algebroid
need not admit a local integration, even after restriction to a
nonempty open subset of its base.

For example, let $H$ be an infinite-dimensional real Hilbert space.
By Hahn-Banach theorem, there is a bounded linear functional
$\Lambda\colon\calL(H)\to\R$ vanishing on compact operators with
$\Lambda(I_H)=1$. On $A=H\times H\to H$ take the zero anchor and,
as in~\cite[Section~2.1]{Sha26}, put
$L(\xi)(y)=\Lambda(D\xi(y))$ and
$[\xi,\eta]=L(\xi)\eta-L(\eta)\xi$
for smooth local sections $\xi,\eta$. The rank-one term in the
product rule gives no contributions to $L(f\xi)$, so $L$ is
$C^\infty$-linear. In particular, $L([\xi,\eta])=0$, which gives
the Jacobi identity. The bracket depends smoothly on the first jets.
On any nonempty open $U\subset H$, take $x\in U$ and $0\ne v\in H$.
For $\xi(y)=y-x$ and $\eta(y)=v$ we have $\xi(x)=0$ but
$[\xi,\eta](x)=v$. With zero anchor, a first-order bracket depends
only on the values of the sections. Thus $A|_U$ is not first-order.
As $U$ is metrizable, Corollary~\ref{s1:cor:integrability} rules out
a local integration over $U$.

It is natural to ask whether the global integrability criterion of
Crainic and Fernandes extends to first-order Banach-Lie algebroids
over arbitrary Hausdorff Banach manifolds. Put
$\mathfrak g_x=\ker\rho_x$ and consider
$P_x(A)=\{u\in\mathfrak g_x:[a_u]=1_x\}$ where $ a_u(t)=u$
 is the constant admissible path over $x$ and $1_x$ is the
class of the zero path at $x$. 
We take classes modulo smooth $A$ homotopy.
Here an admissible path $a$ over $\gamma$ satisfies
$\rho(a)=\dot\gamma$, and a homotopy is a Lie algebroid morphism
$T([0,1]^2)\to A$ whose $\partial_t$- components at $s=0,1$ are the
given paths and whose $\partial_s$ component vanishes at $t=0,1$.

In finite dimensions the monodromy group of
\cite[Definition~3.1]{CF03} is
$N_x(A)=P_x(A)\cap Z(\mathfrak g_x)$, where one may use smooth
homotopies by~\cite[Lemma~1.5]{CF03}. The two sets can differ away
from zero. Near the zero section they agree, locally uniformly in
the base, by Claim~2 in the proof of~\cite[Lemma~4.9]{CF03}.
Indeed, if $u\in P_y(A)$, its exponential in the simply connected
group integrating $\mathfrak g_y$ is central~\cite[Lemma~3.3]{CF03}.
In a local trivialization  $\|\operatorname{ad}_u\|\leq\|C(y)\|\|u\|$. For $u$ sufficiently small, uniformly for $y$ near
$x$, the identity $\exp(\operatorname{ad}_u)=I$ implies
$\operatorname{ad}_u=0$. Thus the two obstructions
in~\cite[Theorem~4.1]{CF03} amount to local uniform discreteness
at zero of the sets $P_y(A)$.
In the Banach setting, we ask whether $A$ admits a global integration
(with possibly non-Hausdorff arrow manifold) if and only if every
$x\in M$ has a trivializing neighborhood $U$ and there exists
$\epsilon>0$ such that, for every $y\in U$, the only element
$u\in P_y(A)$ with $\|u\|<\epsilon$ is $u=0$.

Several ingredients are available in~\cite{Sha26}. These include the
coordinate characterization  for morphisms,
the morphism property of the
Maurer-Cartan form and reconstruction of admissible paths with smooth
parameter dependence. Among integrations with Hausdorff source
fibers, a source-connected,
source-simply connected integration,
if it exists, is unique up to isomorphism by~\cite[Theorem~4.7]{Sha26}.
The coordinate integrations constructed here are candidates for
transverse charts on the Weinstein groupoid, and local Lie II gives
comparison germs between them.
It remains to investigate whether
the condition above suffices to make these charts locally injective
in the path quotient and to construct a smooth Banach-Lie groupoid
structure there, 
without endowing the space of admissible paths with
a differentiable structure or first constructing a local integration
over the entire base.

Section~\ref{s2:sec:preliminaries} fixes our conventions and proves
that the Maurer-Cartan form of a local groupoid is a Lie algebroid
morphism on each source fiber. Section~\ref{s3:sec:coordinates}
constructs a local integration in a bundle trivialization.
Section~\ref{s4:sec:morphisms} proves local Lie II and obtains
comparison maps between coordinate integrations.
Section~\ref{s5:sec:integration} uses these maps to construct an
integration over a paracompact base, proves the two corollaries
and treats the case of Banach-Lie algebras.

\noindent{\it AI Use:} the author used his
Google AI pro Gemini 4 argon (November 2026) for reviewing the mathematical arguments
and language in the first
expanded version of this draft. 
In particular, the author benefited 
from AI assistance in identifying
two errors in the neighborhood constructions in Section~5.3, which the author fixed. All mathematical arguments
were conceived
and independently checked
by the author who takes responsibility for the mathematical content and correctness of the results.

\section{Preliminaries}\label{s2:sec:preliminaries}

All vector bundles are smooth Banach vector bundles. Submersions,
immersions, embeddings, and submanifolds are understood in the split
sense~\cite[Ch.~II, \S 2]{Lan99}. For a submersion $\src\colon\G\to M$,
we write $T^{\src}\G:=\ker(T\src)$ for its source-vertical tangent bundle,
which is a smooth split subbundle of $T\G$. For real Banach spaces $E$ and $F$, we write $\calL(E,F)$ for the Banach
space of bounded linear operators $E\to F$ and $\calL(F):=\calL(F,F)$.
We write $\calL^2_{\mathrm{alt}}(F)$ for the Banach space of bounded
alternating bilinear maps $F\times F\to F$. These spaces carry their
operator norms. We write $\GL(E,F)\subset\calL(E,F)$
for the open subset of bounded linear isomorphisms and
$\GL(F):=\GL(F,F)$.
We use the smooth flow theorem for Banach
spaces also for equations with time and parameters, in the form
of~\cite[Ch.~IV, \S1]{Lan99}. Time and fixed parameters can be
adjoined as variables with derivatives $1$ and $0$.

\subsection{Lie algebroids and their morphisms}

\begin{definition}\label{s2:def:algebroid}
A \emph{Banach-Lie algebroid} over a manifold $M$ consists of a vector
bundle $A\to M$, a smooth vector bundle morphism $\rho\colon A\to TM$
over $\id_M$ (the \emph{anchor}), and a Lie bracket on the space
$\Gamma(U,A)$ of smooth sections for every open $U\subset M$.
These brackets are compatible with
restriction and satisfy the Leibniz rule
\begin{equation}\label{s2:eq:leibniz}
[\xi,f\eta]=f[\xi,\eta]+(\rho(\xi)f)\eta
\end{equation}
for all $\xi,\eta\in\Gamma(U,A)$ and $f\in C^\infty(U)$.

It is \emph{first-order} if each point has a chart $U\subset E$
and a trivialization $A|_U\simeq U\times F$ with smooth maps
$r\colon U\to\calL(F,E)$ and
$C\colon U\to\calL^2_{\mathrm{alt}}(F)$
such that $\rho(x,u)=(x,r(x)u)$ and
\begin{equation}\label{s2:eq:local-bracket}
[\xi,\eta](x)
 =D\eta(x)[r(x)\xi(x)]-D\xi(x)[r(x)\eta(x)]
   +C(x)(\xi(x),\eta(x))
\end{equation}
for every open $O\subset U$, all $\xi,\eta\in C^\infty(O,F)$
and all $x\in O$.
\end{definition}
The bracket of constant sections $u,v$ determines $C(x)(u,v)$ and the Leibniz rule is automatic.
For a change of coordinates $y=\kappa(x)$, $\widetilde u=K(x)u$,
the chain rule gives (cf.~\cite[Remark~2.2]{Sha26})
\begin{equation}\label{s2:eq:change-coeff}
\begin{aligned}
\widetilde r(\kappa(x))K(x)&=D\kappa(x)r(x),\\
\widetilde C(\kappa(x))(K(x)u,K(x)v)
 &=K(x)C(x)(u,v)
 -DK(x)[r(x)u]v+DK(x)[r(x)v]u.
\end{aligned}
\end{equation}
Both transformed coefficients are smooth in the operator norm.
Their uniqueness on overlaps gives~\eqref{s2:eq:local-bracket} in
every trivialization over a base chart.

The anchor of a Banach-Lie algebroid preserves Lie brackets. Indeed,
the Jacobi identity and the Leibniz rule give
\[
\bigl([\rho(\xi),\rho(\eta)]-\rho([\xi,\eta])\bigr)(f)\,\zeta=0
\]
for local sections and functions on a common domain. Where the
fiber is nonzero we can take $\zeta$ nonvanishing locally and use
that local differentials separate tangent vectors. The identity
is automatic on the zero bundle.
For a first-order Banach-Lie algebroid, evaluating
$\rho[\xi,\eta]=[\rho\xi,\rho\eta]$ and the Jacobi identity
on constant local sections gives, for $x\in U$ and $u,v,w\in F$,
the coefficient identities
\begin{equation}\label{s2:eq:anchor-coeff}
Dr(x)[r(x)u]v-Dr(x)[r(x)v]u=r(x)C(x)(u,v),
\end{equation}
\begin{equation}\label{s2:eq:jacobi-coeff}
\sum_{\mathrm{cyc}(u,v,w)}
 \bigl(DC(x)[r(x)u](v,w)+C(x)(u,C(x)(v,w))\bigr)=0.
\end{equation}

Anastasiei~\cite[Definition~3.3]{Ana11} defines morphisms by pullback
of forms in the Banach setting. Cabau and Pelletier~\cite[Definition~21]{CP20}
require pullback to commute with the exterior differential on local
functions and one-forms. For a first-order Banach-Lie algebroid $A$,
we use the sheaf $(\Omega_A,d_A)$ of differential graded algebras of
scalar-valued algebroid forms constructed in~\cite[Section~2]{Sha26}.
In degree $k$, forms are represented in bundle trivializations by smooth
maps into the Banach space of bounded alternating $k$-linear forms on the
typical fiber.

Let $\phi\colon A\to\widetilde A$ be a smooth bundle map over
$f\colon M\to\widetilde M$ between first-order Banach-Lie
algebroids. Following~\cite[Definition~3.2]{Sha26}, we call $\phi$
a \emph{Lie algebroid morphism} if the induced pullback
$\phi^\sharp\colon f^{-1}\Omega_{\widetilde A}\to\Omega_A$ satisfies
\begin{equation}\label{s2:eq:dg}
\phi^\sharp\circ f^{-1}d_{\widetilde A}=d_A\circ\phi^\sharp.
\end{equation}
Equivalently, $d_A\phi^*\alpha=\phi^*d_{\widetilde A}\alpha$
for every locally defined form $\alpha$, on the inverse image of
its domain. We use the terms morphism and isomorphism of Lie
algebroids only for first-order algebroids. Morphisms compose
by functoriality of pullback~\cite[Lemma~3.3]{Sha26}, and the
differential of a smooth map is a morphism of tangent algebroids.

In local trivializations over base charts with $f(U)\subset\widetilde U$,
write $\phi(x,u)=(f(x),P(x)u)$ and denote the coefficient pairs by
$(r,C)$ and $(\widetilde r,\widetilde C)$.
By~\cite[Lemma~3.9]{Sha26}, condition~\eqref{s2:eq:dg} is equivalent
to the following identities in all such trivializations.
\begin{align}
Df(x)r(x)u&=\widetilde r(f(x))P(x)u,\label{s2:eq:dg-anchor}\\
P(x)C(x)(u,v)
 &=\widetilde C(f(x))(P(x)u,P(x)v)+DP(x)[r(x)u]v-DP(x)[r(x)v]u.\label{s2:eq:dg-bracket}
\end{align}

\subsection{Local Lie groupoids}

Given submersions $\src,\tgt\colon \G\to M$, the sets
\[
\begin{aligned}
\G^{(2)}&=\{(g,h)\in\G^2:\src(g)=\tgt(h)\},\\
\G^{(3)}&=\{(g,h,k)\in\G^3:\src(g)=\tgt(h),\ \src(h)=\tgt(k)\},
\end{aligned}
\]
are closed submanifolds of $\G^2$ and $\G^3$, respectively.
For the conventions below see~\cite[Definitions~2.1 and~2.7]{FernMich20}
and~\cite[Section~2.1 and Proposition~2.1]{CMS20}.

\begin{definition}\label{s2:def:local-groupoid}
A \emph{local Banach-Lie groupoid} $\G\rightrightarrows M$ consists of
manifolds $\G$ (the \emph{arrow manifold}) and $M$ (the \emph{base}),
submersions $\src,\tgt\colon\G\to M$,
a smooth unit section $\unit\colon M\to\G$ (written $\unit_x:=\unit(x)$)
satisfying $\src\circ\unit=\tgt\circ\unit=\id_M$, and the following
structure.
\begin{enumerate}[label=\textup{(\roman*)},leftmargin=13mm]
\item A smooth involution $\inverse\colon\G\to\G$, written
$g^{-1}:=\inverse(g)$, satisfying $\unit_x^{-1}=\unit_x$,
$\src\circ\inverse=\tgt$, and $\tgt\circ\inverse=\src$.
\item An open subset $\calD\subset\G^{(2)}$ and a smooth map
$\mult\colon\calD\to\G$, written $\mult(g,h)=gh$, such that
$\src(gh)=\src(h)$ and $\tgt(gh)=\tgt(g)$ for all $(g,h)\in\calD$.
\item For every $g\in\G$, the pairs $(g,\unit_{\src(g)})$,
$(\unit_{\tgt(g)},g)$, $(g^{-1},g)$, and $(g,g^{-1})$ belong to
$\calD$ and satisfy
\[
\begin{gathered}
g\unit_{\src(g)}=g=\unit_{\tgt(g)}g,\\
g^{-1}g=\unit_{\src(g)},\\
gg^{-1}=\unit_{\tgt(g)}.
\end{gathered}
\]
\item For every $(g,h)\in\calD$, the pair $(h^{-1},g^{-1})$ belongs to
$\calD$ and
\begin{equation}\label{s2:eq:anti-law}
(gh)^{-1}=h^{-1}g^{-1}.
\end{equation}
\item (\emph{Strong associativity}) If $(g,h,k)\in\G^{(3)}$ and
$(g,h),(h,k)\in\calD$, then
\begin{equation}\label{s2:eq:associativity}
(gh,k)\in\calD\quad\Longleftrightarrow\quad (g,hk)\in\calD,
\end{equation}
and whenever these conditions hold, $(gh)k=g(hk)$.
\end{enumerate}
\end{definition}

The unit section $\unit\colon M\to\G$ is a closed embedding.
In the presence of~\eqref{s2:eq:anti-law}, it suffices to verify the
forward implication in~\eqref{s2:eq:associativity}, together with the
associative identity. Indeed, if $(g,h),(h,k),(g,hk)\in\calD$, apply
that implication to $(k^{-1},h^{-1},g^{-1})$ and then invert the
result to obtain $(gh,k)\in\calD$ and $(gh)k=g(hk)$.
Strong associativity implies $3$-associativity in the sense
of~\cite[Definition~2.7]{FernMich20}.

For a local Banach-Lie groupoid $\G\rightrightarrows M$, each source
fiber $\G_x:=\src^{-1}(x)$ is a closed Banach submanifold of $\G$,
and we write $R_g(h):=hg$ on the open domain of right multiplication by
$g$ in $\G_{\tgt(g)}$.

\begin{lemma}\label{s2:lem:right-translation}
Let $\G\rightrightarrows M$ be a local Banach-Lie groupoid.
For every $g\in \G$,
right translation $R_g$ is a diffeomorphism from its open domain in
$\G_{\tgt(g)}$ onto the open domain of $R_{g^{-1}}$ in $\G_{\src(g)}$,
with inverse $R_{g^{-1}}$. In particular, the multiplication map
$\mult\colon\calD\to\G$ is a submersion.
\end{lemma}

\begin{proof}
For $(h,g)\in\calD$, the pairs $(g,g^{-1})$ and $(h,gg^{-1})$
belong to $\calD$. By~\eqref{s2:eq:associativity},
$(hg,g^{-1})\in\calD$ and $(hg)g^{-1}=h$. Interchanging $g$ and
$g^{-1}$ proves the assertion about right translations. Multiplication
is the smooth involution $(h,g)\mapsto(hg,g^{-1})$ of $\calD$
followed by the submersion $\pr_1|_{\calD}$, since $\pr_1$ on
$\G^{(2)}$ is a pullback of $\tgt$.
\end{proof}

\begin{definition}\label{s2:def:local-morphism}
Let $\G\rightrightarrows M$ and $\calH\rightrightarrows N$ be local
Banach-Lie groupoids, and let $f\colon M\to N$ be smooth. A \emph{local
morphism representative} over $f$ is a smooth map
$\Phi\colon \G_0\to\calH$ defined on an open neighborhood $\G_0$ of
$\unit_\G(M)$ with the following properties.
\begin{enumerate}[label=\textup{(\arabic*)},leftmargin=13mm]
\item $\src_\calH\circ\Phi=f\circ\src_\G|_{\G_0}$,
$\tgt_\calH\circ\Phi=f\circ\tgt_\G|_{\G_0}$, and
$\Phi\circ\unit_\G=\unit_\calH\circ f$.
\item There is an open subset $\calD_\Phi$ of $\calD_\G$ containing
$(\unit_\G(x),\unit_\G(x))$ for every $x\in M$ such that for every
$(g,h)\in\calD_\Phi$, the elements $g,h,gh$ lie in $\G_0$, the
pair $(\Phi(g),\Phi(h))$ lies in $\calD_\calH$, and
$\Phi(gh)=\Phi(g)\Phi(h)$.
\item There is an $\inverse_\G$-invariant open neighborhood
$\calI_\Phi\subset\G_0$ of $\unit_\G(M)$ such that
$\Phi\circ\inverse_\G=\inverse_\calH\circ\Phi$ on $\calI_\Phi$.
\end{enumerate}
Two representatives define the same \emph{germ along the unit section},
denoted $[\Phi]$, if they agree on an open neighborhood of
$\unit_\G(M)$. They then cover the same base map
$f$, since $\src_\calH\circ\Phi\circ\unit_\G=f$.
Writing
$A_\G:=T^{\src_\G}\G|_{\unit_\G(M)}$, the differential of $\Phi$ induces
a smooth vector bundle morphism $\Lie(\Phi)\colon A_\G\to A_\calH$ over
$f$ given by
$(\Lie\Phi)_x
 = T_{\unit_\G(x)}\Phi|_{A_{\G,x}}\colon
 A_{\G,x}\to A_{\calH,f(x)}.$
We say that $\Phi$ \emph{integrates} a bundle map
$\phi\colon A_\G\to A_\calH$ if $\Lie(\Phi)=\phi$.
\end{definition}

We include (3) for convenience.On the open neighborhood of the units
where $(g^{-1},g)\in\calD_\Phi$, (1)--(2) give
$\Phi(g^{-1})\Phi(g)=\Phi(g)^{-1}\Phi(g)$. Cancel on the right and
intersect the neighborhood with its inverse to obtain (3).
For $\Psi\circ\Phi$ take the inverse image under $\Phi$ of the
domain of $\Psi$, and restrict $\calD_\Phi$ to pairs with
$(\Phi(g),\Phi(h))\in\calD_\Psi$. These domains contain the units
and diagonal unit pairs, respectively. Restriction to smaller
neighborhoods gives the same germ, so cmposition descends to germs.
For an open $O\subset M$ write
$\G|_O=\src^{-1}(O)\cap\tgt^{-1}(O)$. Any inversion invariant open
subset of $\G|_O$ containing $\unit(O)$, including $\G|_O$ itself,
is a local Banach-Lie groupoid over $O$ when we retain exactly
the defined products with values in the subset. Indeed, once both
inner products are retained, the two outer products in
\eqref{s2:eq:associativity} have the same domain of definition
and the same value.

\subsection{The Lie functor}
The following result is the local version of the differentiation theorem
in~\cite[Theorem~2.12]{Sha26}.
\begin{proposition}
\label{s2:prop:LieFunctor}
Every local Banach-Lie groupoid $\G\rightrightarrows M$ determines
a first-order Banach-Lie algebroid $\Lie(\G):=A_\G=T^{\src}\G|_{\unit(M)}$ with
anchor $\rho_\G:=T\tgt|_{A_\G}$  and Lie bracket induced by
right-invariant source-vertical vector fields. Its Maurer-Cartan form $\omega_\G\colon T^{\src}\G\to A_\G$
covering $\tgt$, defined by$\omega_{\G,g}:=T_gR_{g^{-1}}\colon T_g^{\src}\G\to A_{\G,\tgt(g)},$
is smooth, fiberwise invertible and right-invariant, and satisfies
$\rho_\G\circ\omega_\G=T\tgt|_{T^{\src}\G}$. For every $x\in M$,
its restriction $\omega_{\G,x}\colon T\G_x\to A_\G$ to the source fiber
is a Lie algebroid morphism over $\tgt|_{\G_x}$.
\end{proposition}

\begin{proof}
By Lemma~\ref{s2:lem:right-translation}, $\omega_\G$ is the inverse
of the smooth bundle isomorphism $\tgt^*A_\G\to T^{\src}\G$, $(g,v)\mapsto T_{\unit_{\tgt(g)}}R_g$.
Differentiating $\tgt(hg^{-1})=\tgt(h)$ at $h=g$ gives
$\rho_\G\circ\omega_\G=T\tgt|_{T^{\src}\G}$.
Let $U\subset M$ be open. For $\xi\in\Gamma(U,A_\G)$ define
$\vec\xi(g):=T_{\unit_{\tgt(g)}}R_g\,\xi(\tgt(g))$,
with $\vec\xi(\unit_x)=\xi(x)$. This is 
a smooth source-vertical vector field on $\tgt^{-1}(U)$. For $(h,g)\in\calD$, both $R_g\circ R_h$
and $R_{hg}$ are defined near 
$\unit_{\tgt(h)}$ in $\G_{\tgt(h)}$.
By strong associativity they agree there. differentiation gives
$T_hR_g\circ T_{\unit_{\tgt(h)}}R_h=T_{\unit_{\tgt(h)}}R_{hg}$.
Thus $\vec\xi$ is right-invariant, and
\begin{equation}\label{s2:eq:mc-right}
\omega_{\G,gh}\circ T_gR_h|_{T_g^{\src}\G}
=\omega_{\G,g},
\qquad (g,h)\in\calD_\G.
\end{equation}
The bracket of two such fields is tangent to the source fibers
and is preserved by right translations. Setting
$[\xi,\eta](x):=[\vec\xi,\vec\eta](\unit_x)$ gives
$\overrightarrow{[\xi,\eta]}=[\vec\xi,\vec\eta]$ and hence a sheaf of
Lie brackets.
To check the first-order condition, take a base chart $V\subset E$
and source-adapted coordinates $\chi\colon\Omega\to\G$ near a unit.
Here $\Omega\subset V\times F$ is an open neighborhood of $V\times\{0\}$,
$\src(\chi(y,z))=y$, and $\chi(y,0)=\unit_y$.
Restrict $\Omega$ to $(\tgt\circ\chi)^{-1}(V)$, and write
$\tau:=\tgt\circ\chi$ in base coordinates. In the induced
trivialization $A_\G|_V\simeq V\times F$, $\omega_\G$ is represented
by $(y,z,w)\mapsto(\tau(y,z),B(y,z)w)$, where $B(y,0)=I_F$.
The map $B\colon\Omega\to\GL(F)$ is smooth in the operator norm
by~\cite[Lemma~1.1]{Sha26}.
Writing $\xi$ also for its coordinate representative, the vertical
component of $\vec\xi$ is $B(y,z)^{-1}\xi(\tau(y,z))$.
Differentiating at the unit gives
\[
D_z\bigl(B^{-1}(\xi\circ\tau)\bigr)(y,0)[w]
=D\xi(y)[D_z\tau(y,0)w]
-D_zB(y,0)[w]\xi(y).
\]
Computing the bracket at $z=0$ gives the local
representation~\eqref{s2:eq:local-bracket} with
\[
\begin{gathered}
r(y)=D_z\tau(y,0),\\
C(y)(u,v)=D_zB(y,0)[v]u-D_zB(y,0)[u]v.
\end{gathered}
\]
Both coefficients are smooth in the operator norm, as required.

Finally, for $\alpha\in\Omega^k_{A_\G}(U)$, we have on
$\G_x\cap\tgt^{-1}(U)$
\[
(\omega_{\G,x}^*\alpha)(\vec\xi_1,\ldots,\vec\xi_k)
=\alpha(\xi_1,\ldots,\xi_k)\circ\tgt,
\]
with $\omega_{\G,x}^*\alpha=\alpha\circ\tgt$ for $k=0$.
Since $\vec\xi$ is $\tgt$-related to $\rho_\G\xi$ and
$[\vec\xi,\vec\eta]=\overrightarrow{[\xi,\eta]}$, we get
$d_{\mathrm{dR}}\omega_{\G,x}^*\alpha
=\omega_{\G,x}^*d_{A_\G}\alpha$
when evaluated on right-invariant fields, as in
\cite[Lemma~4.1]{Sha26}. Such local fields attain arbitrary tangent
values at each point of $\G_x\cap\tgt^{-1}(U)$, so the identity holds
as an equality of forms in every degree. Thus $\omega_{\G,x}$ is a Lie algebroid morphism.
\end{proof}

In particular, the restrictions of $\G$ considered above have
Lie algebroid $\Lie(\G)|_O$.

We will test the morphism condition on source fibers using the
following observation.

\begin{lemma}\label{s2:lem:surjective-dg}
Let $A\to M$ and $\widetilde A\to \widetilde M$ be first-order Banach-Lie
algebroids and let $\phi\colon A\to \widetilde A$ be a smooth bundle map. Suppose that for every
$x\in M$ there exist a manifold $N$, a point $p\in N$, and
a Lie algebroid morphism $\vartheta\colon TN\to A$ over a smooth map
$q\colon N\to M$ with $q(p)=x$ such that $\vartheta_p\colon T_pN\to A_x$
is surjective and $\phi\circ\vartheta$ is a Lie algebroid morphism. Then
$\phi$ is a Lie algebroid morphism. Moreover, if a Lie algebroid
morphism is a smooth vector bundle isomorphism, then its inverse is also
a Lie algebroid morphism.
\end{lemma}

\begin{proof}
For a local form $\alpha$ near the image of $x$ the morphism
identities near $p$ give
$\vartheta^*(d_A\phi^*\alpha-\phi^*d_{\widetilde A}\alpha)=0.$
Surjectivity of $\vartheta_p$ makes pullback injective on forms
at $x$. The last assertion follows by inverting the pullback
in~\eqref{s2:eq:dg}.
\end{proof}

\begin{proposition}\label{s2:prop:diff}
For a local morphism representative $\Phi\colon\G_0\to\calH$ over $f$,
the bundle map $\phi:=\Lie(\Phi)$ is a Lie algebroid morphism. On an
open neighborhood of the unit section,
\begin{equation}\label{s2:eq:intertwine}
\omega_{\calH,\Phi(g)}\circ T_g\Phi|_{T_g^{\src}\G}
 =\phi_{\tgt(g)}\circ\omega_{\G,g}.
\end{equation}
\end{proposition}

\begin{proof}
The set $W:=\{g\in\G_0:(\unit_{\tgt(g)},g)\in\calD_\Phi\}$ is an open
neighborhood of $\unit_\G(M)$. For $g\in W$, differentiating
multiplicativity $\Phi(hg)=\Phi(h)\Phi(g)$ in its first variable
$h\in\G_{\tgt(g)}$ at $h=\unit_{\tgt(g)}$ give
\[
T_g\Phi\circ T_{\unit_{\tgt(g)}}R_g
 =T_{\unit_{f(\tgt(g))}}R_{\Phi(g)}\circ\phi_{\tgt(g)}.
\]
This gives~\eqref{s2:eq:intertwine} on $W$. On $W_x:=W\cap\G_x$
we obtain
$\phi\circ\omega_{\G,x}|_{TW_x}
 =\omega_{\calH,f(x)}\circ T(\Phi|_{W_x})$. 
The right hand side is a morphism by Proposition~\ref{s2:prop:LieFunctor}.
Apply Lemma~\ref{s2:lem:surjective-dg} at $\unit_x$ where
$\omega_{\G,\unit_x}$ is the identity.
\end{proof}

Differentiation is independent of representatives and the chain rule
makes it a functor on local morphism germs.

\subsection{Variations and path reconstruction}
Let $I,J\subset\R$ be intervals with nonempty interior and
$A\to M$ a first-order Banach-Lie algebroid. For a smooth bundle map
$\Psi\colon T(I\times J)\to A$ over $\gamma$, we impose the
morphism condition on the interior. Write $a,b$ for the fiber
components of $\Psi(\partial_t),\Psi(\partial_s)$ in a local
trivialization. By~\eqref{s2:eq:dg-anchor}--\eqref{s2:eq:dg-bracket},
$\Psi$ is a Lie algebroid morphism if and only if
\begin{equation}\label{s2:eq:square}
\begin{cases}
\partial_t\gamma=r(\gamma)a,\\
\partial_s\gamma=r(\gamma)b,\\
\partial_s a-\partial_t b=C(\gamma)(a,b).
\end{cases}
\end{equation}
The equations extend to the boundary by continuity.
Compare~\cite[Lemma~4.2]{Sha26} and~\cite[Lemma~2.7]{CMS20}.

\begin{lemma}\label{s2:lem:variation}
Let $I,J\subset\R$ be intervals with nonempty interior, and let
$\Psi_1,\Psi_2\colon T(I\times J)\to A$ be Lie algebroid morphisms over
the same smooth map $\gamma\colon I\times J\to M$. If their values on
$\partial_t$ agree everywhere and their values on $\partial_s$ agree
along $t=t_0$ for some $t_0\in I$, then $\Psi_1=\Psi_2$.
\end{lemma}

\begin{proof}
For fixed $s$, the difference $d=b_1-b_2$ satisfy
$\partial_t d=-C(\gamma)(a,d)$ in each trivialization
by~\eqref{s2:eq:square}. Its zero set is closed in $I$ and open
by uniqueness. It contains $t_0$.
\end{proof}

\begin{lemma}\label{s2:lem:reconstruction}
Let $\vartheta\colon TN\to A$ be a smooth fiberwise linear isomorphism
covering a smooth map $q\colon N\to M$ (that is, $TN\simeq q^*A$). Let
$I\subset\R$ be an interval and let $c_1,c_2\colon I\to N$ be smooth
curves. If $c_1(t_0)=c_2(t_0)$ for some $t_0\in I$ and
$\vartheta(\dot c_1(t))=\vartheta(\dot c_2(t))$ for all $t\in I$, then
$c_1=c_2$.
\end{lemma}

\begin{proof}
Near any time of coinsidence choose a chart on $N$ and a
trivialization of $A$ in which $\vartheta$ is represented by $B$.
If $u(t)$ is the common fiber component, both curves solve
$\dot z=B(z)^{-1}u(t)$ with the same initial value.
Their coincidence set is nonempty, open by uniqueness and closed
since $N$ is Hausdorff. Hence it is all of $I$.
\end{proof}

\section{Local integration in coordinates}\label{s3:sec:coordinates}

We apply the spray construction of~\cite[Sections~3.1--3.3]{CMS20}
in a bundle trivialization, with spray $(x,u)\mapsto(r(x)u,0)$.
We obtain the realization form from an operator-valued ODE and
derive the Maurer-Cartan equation from~\eqref{s2:eq:jacobi-coeff}
(cf.~\cite[Theorems~3.3 and~3.5]{Yud16}).

\begin{theorem}\label{s3:thm:pointwise}
Let $A\to M$ be a first-order Banach-Lie algebroid and $x_0\in M$.
Given a base chart and bundle trivialization around $x_0$, there exist a smaller
chart domain $U$ with the restricted trivialization $A|_U\simeq U\times F$
and an open neighborhood $\G\subset U\times F$ of $U\times\{0\}$
carrying a local Banach-Lie groupoid structure over $U$, with source
$\src(x,u)=x$ and unit section $\unit_x=(x,0)$, whose Lie algebroid is
isomorphic to $A|_U$ over $\id_U$ under the canonical identification
$T^{\src}_{\unit_x}\G\simeq F$.
\end{theorem}

\subsection{The realization form}

Fix a base chart $U_0\subset E$ around $x_0$ and a bundle trivialization
$A|_{U_0}\simeq U_0\times F$ with smooth coefficients
$r\colon U_0\to\calL(F,E)$ and $C\colon U_0\to\calL^2_{\mathrm{alt}}(F)$.
We use the coefficient identities~\eqref{s2:eq:anchor-coeff}
and~\eqref{s2:eq:jacobi-coeff}.
Choose an open ball $U\subset U_0$ about $x_0$ on which
$\|C(x)\|\le M_0$ for some $M_0>0$, using continuity at $x_0$. For
each $(x,u)\in U\times F$, let $\gamma_{x,u}$ denote the maximal
solution in $U$ of the initial value problem
\begin{equation}\label{s3:eq:gammaODE}
\begin{cases}
\dot\gamma_{x,u}(t)=r(\gamma_{x,u}(t))u,\\
\gamma_{x,u}(0)=x.
\end{cases}
\end{equation}
The spray vector field $(x,u)\mapsto(r(x)u,0)$ on $U\times F$ is smooth,
hence has an open maximal flow domain
$\calD_{\mathsf{Fl}}\subset\R\times(U\times F)$ and smooth flow
$(t,x,u)\mapsto(\gamma_{x,u}(t),u)$. In particular, $\gamma_{x,0}(t)=x$
for all $t\in\R$.

Rescaling time in~\eqref{s3:eq:gammaODE} gives
\begin{equation}\label{s3:eq:scaling}
 \gamma_{x,\lambda u}(t)=\gamma_{x,u}(\lambda t)
 \qquad ((\lambda t,x,u)\in\calD_{\mathsf{Fl}}).
\end{equation}
If $(1,x,u)\in\calD_{\mathsf{Fl}}$, reversing time gives
\begin{equation}\label{s3:eq:reverse}
 \gamma_{\gamma_{x,u}(1),-u}(t)=\gamma_{x,u}(1-t)
 \qquad (0\le t\le 1).
\end{equation}
In both cases the reparametrized solution on the right ensures
existence on the left by maximality.

For each $(x,u)\in U\times F$, consider on the maximal existence interval
of $\gamma_{x,u}$ the inhomogeneous linear operator-valued ODE for
$B_t(x,u)\in\calL(F)$
\begin{equation}\label{s3:eq:BtODE}
\begin{cases}
\dot B_t(x,u)=I_F-C(\gamma_{x,u}(t))(u,\cdot)\circ B_t(x,u),\\
B_0(x,u)=0.
\end{cases}
\end{equation}
The operator coefficient is bounded on every compact subinterval
of the existence interval of $\gamma_{x,u}$, so the linear equation
has a solution on that whole interval. The combined system is the
flow equation of the smooth vector field
\[
 (\gamma,u,B)\longmapsto
 \big(r(\gamma)u,0,I_F-C(\gamma)(u,\cdot)\circ B)
\]
on $U\times F\times\calL(F)$. 
Thus $(t,x,u)\mapsto B_t(x,u)$ is
smooth in the operator norm on $\calD_{\mathsf{Fl}}$.

Suppose $(1,x,u)\in\calD_{\mathsf{Fl}}$ and set $a:=M_0\|u\|$.
Integrating~\eqref{s3:eq:BtODE}
gives $\|B_t(x,u)\|\le t+a\int_0^t\|B_s(x,u)\|\,\dd s$ for
$0\le t\le 1$, so Gronwall's inequality yields
\[
\|B_t(x,u)\|\le t e^{at}\qquad (0\le t\le 1).
\]
Substituting this bound into the integral form of~\eqref{s3:eq:BtODE}
at $t=1$, we obtain
\begin{equation}\label{s3:eq:Bestimate}
\|B_1(x,u)-I_F\|
 \le a\int_0^1 s e^{as}\,\dd s\le\tfrac12 a e^a.
\end{equation}
Choose $\varepsilon>0$ small enough that
$ M_0\varepsilon e^{M_0\varepsilon}<2$, and set
\[
\G:=\bigl\{(x,u)\in U\times F:\ \|u\|<\varepsilon,\quad
  [0,1]\times\{(x,u)\}\subset\calD_{\mathsf{Fl}}\bigr\}.
\]
By~\eqref{s3:eq:Bestimate} and the Neumann series criterion,
$B_1(x,u)\in\GL(F)$ for all $(x,u)\in\G$.

The time-one domain of the flow is open, so $\G$ is an open
neighborhood of $U\times\{0\}$. By~\eqref{s3:eq:scaling}
and~\eqref{s3:eq:reverse}, it contains $(x,\lambda u)$ for
$0\le\lambda\le1$ and $(\gamma_{x,u}(1),-u)$ whenever it
contains $(x,u)$.

On $\G$, let $\src:=\pr_U|_{\G}$ and $\G_x:=\src^{-1}(x)$.
Define $\tau(x,u):=\gamma_{x,u}(1)$ and
$B(x,u):=B_1(x,u)$. At $u=0$, \eqref{s3:eq:BtODE} integrates directly to
$B_t(x,0)=tI_F$, so $B(x,0)=I_F$. The \emph{realization form} is the
smooth bundle map covering $\tau$ given by
\begin{equation}\label{s3:eq:theta}
\begin{gathered}
\omega\colon T^{\src}\G\to A|_U,\\
\omega_{(x,u)}(0,v):=(\tau(x,u),B(x,u)v).
\end{gathered}
\end{equation}
It identifies $T^{\src}\G$ with $\tau^*(A|_U)$. By skew-symmetry,
$t\mapsto tu$ solves the equation for $B_t(x,\lambda u)u$ with
initial value zero. At $t=1$ this and~\eqref{s3:eq:scaling} give
\begin{equation}\label{s3:eq:radialB}
\begin{gathered}
B(x,\lambda u)u=u,\\
\tau(x,\lambda u)=\gamma_{x,u}(\lambda)
\qquad (0\le\lambda\le 1).
\end{gathered}
\end{equation}

\subsection{The Maurer-Cartan equation}

\begin{proposition}\label{s3:prop:anchor-MC}
For every $x\in U$, the restriction of the realization form
$\omega_x\colon T\G_x\to A|_U$ is a Lie algebroid morphism over
$\tau|_{\G_x}$. In coordinates, this is equivalent to the identities
\begin{align}
D_u\tau(x,u)[w]&=r(\tau(x,u))B(x,u)w,\label{s3:eq:anchorfinal}\\
D_uB(x,u)[v]w-D_uB(x,u)[w]v
 &=-C(\tau(x,u))(B(x,u)v,B(x,u)w).\label{s3:eq:MCbilinear}
\end{align}
\end{proposition}

\begin{proof}
Fix $(x,u)\in\G$, write $\gamma:=\gamma_{x,u}$, and let $w\in F$. The
variation $Y(t):=D_u\gamma_{x,u}(t)[w]$ satisfies the linear ODE
\begin{equation}\label{s3:eq:Yvar}
\begin{cases}
\dot Y=Dr(\gamma)[Y]u+r(\gamma)w,\\
Y(0)=0.
\end{cases}
\end{equation}
Set $b(t):=B_t(x,u)w$ and $Z(t):=r(\gamma(t))b(t)$. Differentiating and
applying~\eqref{s3:eq:BtODE} together with~\eqref{s2:eq:anchor-coeff} gives
\[
\begin{aligned}
\dot Z
 &=Dr(\gamma)[r(\gamma)u]b+r(\gamma)\bigl(w-C(\gamma)(u,b)\bigr)\\
 &=Dr(\gamma)[r(\gamma)b]u+r(\gamma)w=Dr(\gamma)[Z]u+r(\gamma)w,
\end{aligned}
\]
with $Z(0)=0$. By uniqueness for~\eqref{s3:eq:Yvar}, $Y=Z$, that is,
\begin{equation}\label{s3:eq:timeanchor}
D_u\gamma_{x,u}(t)[w]=r(\gamma_{x,u}(t))B_t(x,u)w.
\end{equation}
Evaluating at $t=1$ proves~\eqref{s3:eq:anchorfinal}.

To prove~\eqref{s3:eq:MCbilinear}, let $v,w\in F$ and define
$b(t):=B_t(x,u)v$, $c(t):=B_t(x,u)w$, and
\[
\begin{aligned}
H(t)&:=D_u(B_t(x,u)w)[v],\\
J(t)&:=D_u(B_t(x,u)v)[w],\\
\Lambda(t)&:=C(\gamma(t))(b(t),c(t)).
\end{aligned}
\]
Differentiating~\eqref{s3:eq:BtODE} in $u$ and using~\eqref{s3:eq:timeanchor}
yields
\begin{align*}
\dot H&=-DC(\gamma)[r(\gamma)b](u,c)-C(\gamma)(v,c)-C(\gamma)(u,H),
 \\
\dot J&=-DC(\gamma)[r(\gamma)c](u,b)-C(\gamma)(w,b)-C(\gamma)(u,J).
\end{align*}
On the other hand, differentiating $\Lambda$ in $t$ and substituting
$\dot b=v-C(\gamma)(u,b)$ and $\dot c=w-C(\gamma)(u,c)$ gives
\[
\begin{split}
\dot\Lambda={}&DC(\gamma)[r(\gamma)u](b,c)+C(\gamma)(v,c)+C(\gamma)(b,w)\\
  &-C(\gamma)(C(\gamma)(u,b),c)-C(\gamma)(b,C(\gamma)(u,c)).
\end{split}
\]
Put $\Theta:=H-J+\Lambda$. Combining these three derivatives
and using skew-symmetry, we obtain
\[
\begin{aligned}
\dot\Theta+C(\gamma)(u,\Theta)
 &=\sum_{\mathrm{cyc}(u,b,c)}
   \bigl(DC(\gamma)[r(\gamma)u](b,c)
         +C(\gamma)(u,C(\gamma)(b,c))\bigr)=0,
\end{aligned}
\]
by~\eqref{s2:eq:jacobi-coeff}. As $B_0=0$,
$\Theta(0)=0$ so $\Theta$ vanishes. At $t=1$ this is
\eqref{s3:eq:MCbilinear}. Together with~\eqref{s3:eq:anchorfinal}
it gives the morphism condition
\eqref{s2:eq:dg-anchor}- \eqref{s2:eq:dg-bracket}.
\end{proof}

\subsection{The local groupoid structure}

On $\G$ put
\begin{equation}\label{s3:eq:struct}
\src(x,u)=x,\quad \tgt(x,u)=\tau(x,u),\quad
\unit_x=(x,0),\quad (x,u)^{-1}=(\tau(x,u),-u).
\end{equation}
By~\eqref{s3:eq:reverse}, inversion is a smooth involution of $\G$
interchanging source and target and fixing the units.Both $\src$
and $\tgt=\src\circ\inverse$ are submersions.

In coordinates, the manifold $\G^{(2)}$ of composable pairs is identified
with the open subset $\Omega_{\mathrm{pair}}\subset U\times F\times F$
via the diffeomorphism
\begin{equation}\label{s3:eq:pairchart}
\begin{gathered}
\Omega_{\mathrm{pair}}:=\{(y,v,u)\in U\times F\times F:
  (y,v)\in\G,\ (\tau(y,v),u)\in\G\},\\
(y,v,u)\mapsto\bigl((\tau(y,v),u),(y,v)\bigr)\in\G^{(2)}.
\end{gathered}
\end{equation}
For $b=(y,v)$ and $a=(\tau(y,v),u)$, consider the reconstruction ODE in
the source fiber $\G_y$
\begin{equation}\label{s3:eq:zODE}
\begin{cases}
\dot z(\lambda)=B(y,z(\lambda))^{-1}u,\\
z(0)=v.
\end{cases}
\end{equation}
Let $\calD\subset\G^{(2)}$ consist of those pairs $(a,b)$ for which
the solution $z_{a,b}$ exists in $\G_y$ throughout $[0,1]$.
Smooth dependence on $(y,v,u)$ gives an open domain $\calD$ and
a smooth multiplication $\mult(a,b)=ab:=(y,z_{a,b}(1))$.
By~\eqref{s3:eq:anchorfinal} and~\eqref{s3:eq:zODE},
\[
\frac{\dd}{\dd\lambda}\tau(y,z_{a,b}(\lambda))
 =r(\tau(y,z_{a,b}(\lambda)))u,
\]
with initial value $\tau(y,v)=\src(a)$. Uniqueness
for~\eqref{s3:eq:gammaODE} therefore yields
\begin{equation}\label{s3:eq:targetpath}
\begin{gathered}
\tau(y,z_{a,b}(\lambda))=\gamma_{\src(a),u}(\lambda)
 \qquad (0\le\lambda\le 1),\\
\src(ab)=\src(b),\\
\tgt(ab)=\tgt(a).
\end{gathered}
\end{equation}

For $a=(x,u)\in\G$ and $\lambda\in[0,1]$, write $\lambda a:=(x,\lambda u)$.

\begin{lemma}\label{s3:lem:mrad}
If $(a,b)\in\calD$, then $(\lambda a,b)\in\calD$ for all
$0\le\lambda\le 1$, and
\begin{equation}\label{s3:eq:radial-mult}
\mult(\lambda a,b)=(\src(b),z_{a,b}(\lambda)).
\end{equation}
Moreover, for every $a=(x,u)\in\G$ with $y=\tau(x,u)$, the pairs
$(\unit_y,a)$, $(a,\unit_x)$, $(a^{-1},a)$, and $(a,a^{-1})$ belong to
$\calD$ and satisfy the identities in
Definition~\ref{s2:def:local-groupoid}\textup{(iii)}.
\end{lemma}

\begin{proof}
The solution for $(\lambda a,b)$ is $t\mapsto z_{a,b}(\lambda t)$,
which stays in $\G_{\src(b)}$ for $0\le t\le1$.
For the four pairs in the statement the solutions, in order, are
$u$, $\lambda u$,  $(1-\lambda)u$,  and $(\lambda-1)u$. 
They lie on the segments from the zero section to $a$ or $a^{-1}$
in the respective source fibers and solve~\eqref{s3:eq:zODE}
by~\eqref{s3:eq:radialB}. Their endpoints give the required identities.
\end{proof}

We prove right invariance as in~\cite[Lemma~3.11]{CMS20}.

\begin{lemma}\label{s3:lem:right}
For $b\in\G$, let $R_b(h)=hb$ on the open subset
$\{h\in\G_{\tgt(b)}:(h,b)\in\calD\}$. For every $(a,b)\in\calD$ we have
\begin{equation}\label{s3:eq:right-invariance}
\omega_{ab}\circ T_aR_b|_{T_a^{\src}\G}=\omega_a.
\end{equation}
\end{lemma}

\begin{proof}
Write $a=(x,u)$ and $b=(y,v)$, with $x=\tau(y,v)$.
For $w\in F$ put $u(s)=u+sw$ and consider
\[
 \Gamma(\lambda,s)=(x,\lambda u(s)),\qquad
 \Delta(\lambda,s)=\mult(\Gamma(\lambda,s),b).
\]
By Lemma~\ref{s3:lem:mrad} and openness of $\calD$, these maps
are smooth on a neighborhood of $[0,1]\times\{0\}$. Work on
$[0,1]\times(-\delta,\delta)$ inside this neighborhood.
By Proposition~\ref{s3:prop:anchor-MC}, the maps
$\omega_x\circ T\Gamma$ and $\omega_y\circ T\Delta$ are Lie
algebroid morphisms. They cover the same map
$(\lambda,s)\mapsto\gamma_{x,u(s)}(\lambda)$ by
\eqref{s3:eq:radialB} and~\eqref{s3:eq:targetpath}.
On $\partial_\lambda$ both have fiber component $u(s)$,
by~\eqref{s3:eq:radialB} for $\Gamma$ and
\eqref{s3:eq:zODE}--\eqref{s3:eq:radial-mult} for $\Delta$.
At $\lambda=0$ both vanish on $\partial_s$, since
$\Gamma(0,s)=\unit_x$ and $\Delta(0,s)=b$.
Lemma~\ref{s2:lem:variation} identifies the two morphisms.
Evaluating on $\partial_s$ at $(1,0)$ proves
\eqref{s3:eq:right-invariance} on $(0,w)$.
\end{proof}

We verify associativity on the set
\[
\calT:=\Bigl\{(a,b,c)\in\G^{(3)}:\ \begin{aligned}
 &(a,b),(b,c),(ab,c),(a,bc)\in\calD,\\
 &(\mult(\lambda a,b),c)\in\calD\quad\forall\,\lambda\in[0,1]
\end{aligned}\Bigr\}.
\]

\begin{proof}[Proof of Theorem~\ref{s3:thm:pointwise}]
The first four pair conditions defining $\calT$ are open.
On their intersection, Lemma~\ref{s3:lem:mrad} makes
$(\lambda,a,b,c)\mapsto(\mult(\lambda a,b),c)$ a continuous map
to $\G^{(2)}$ for $0\le\lambda\le1$. Compactness of $[0,1]$
therefore makes $\calT$ open in $\G^{(3)}$. It contains every
diagonal unit triple.

As in~\cite[Lemma~3.12]{CMS20}, take $(a,b,c)\in\calT$ with
$a=(x,u)$ and compare the curves
\[
 c_1(\lambda)=((\lambda a)b)c,\qquad c_2(\lambda)=(\lambda a)(bc).
\]
The last condition defining $\calT$ ensures that $c_1$ exists
throughout $[0,1]$. For $c_2$ this follows from $(a,bc)\in\calD$
and Lemma~\ref{s3:lem:mrad}. Both curves lie in $\G_{\src(c)}$
and start at $bc$. By~\eqref{s3:eq:right-invariance}
and~\eqref{s3:eq:radialB},
\[
\omega_{c_1(\lambda)}(\dot c_1(\lambda))
 =\omega_{\lambda a}\bigl(\tfrac{\dd}{\dd\lambda}(\lambda a)\bigr)
 =(\gamma_{x,u}(\lambda),u)
 =\omega_{c_2(\lambda)}(\dot c_2(\lambda)).
\]
By Lemma~\ref{s2:lem:reconstruction}, $c_1=c_2$ on $[0,1]$. Evaluating
at $\lambda=1$ gives $(ab)c=a(bc)$.

We now choose the arrow domain on which the full local groupoid axioms
hold. By openness of $\calD$ and $\calT$ at the unit pair and triple
over $x_0$, choose an open neighborhood $L$ of $(x_0,0)$ in $\G$ with
$L^{(2)}\subset\calD$ and $L^{(3)}\subset\calT$, where the superscripts
refer to composable tuples. Replacing $L$ by
$L\cap\inverse^{-1}(L)$, we may assume it is inversion-invariant.
Continuity of multiplication at the unit pair gives an open,
inversion-invariant neighborhood $K\subset L$ of $(x_0,0)$ such that
$\mult(K^{(2)})\subset L$.

For $(a,b)\in K^{(2)}$, set $q:=ab$ and $p:=b^{-1}a^{-1}$. All of
$a,b,a^{-1},b^{-1},p,q,q^{-1}$ belong to $L$, and the triples
$(q,b^{-1},a^{-1})$, $(a,b,b^{-1})$, and $(q^{-1},q,p)$ belong to
$L^{(3)}\subset\calT$. Associativity on $\calT$ and Lemma~\ref{s3:lem:mrad}
therefore give
\[
qp=q(b^{-1}a^{-1})=((ab)b^{-1})a^{-1}=(a(bb^{-1}))a^{-1}
 =aa^{-1}=\unit_{\tgt(a)}=\unit_{\tgt(q)},
\]
and consequently
\[
q^{-1}=q^{-1}\unit_{\src(q^{-1})}=q^{-1}(qp)=(q^{-1}q)p=\unit_{\src(q)}p=p.
\]
In particular, inversion reverses multiplication on $K^{(2)}$.

Choose an open ball $V\subset U$ about $x_0$ and $\delta>0$ such that
$V\times\{u:\|u\|<\delta\}\subset K$. Define
\[
\begin{aligned}
\G'&:=\{(x,u)\in\G:x\in V,\ \|u\|<\delta,
   \ \gamma_{x,u}([0,1])\subset V\},\\
\calD'&:=\{(a,b)\in(\G')^{(2)}:ab\in\G'\}.
\end{aligned}
\]
Since $\G'\subset K$, all composable pairs of its arrows belong
to the auxiliary domain $\calD$. The condition on the trajectory
is open by compactness of $[0,1]$. Equations~\eqref{s3:eq:scaling}
and~\eqref{s3:eq:reverse} show that $\G'$ contains $\lambda a$
and $a^{-1}$ whenever it contains $a$ and $0\le\lambda\le1$.
It contains the units over $V$, and both source and target restrict
to submersion onto $V$.

The domain $\calD'$ is open. The source and target identities and
the four unit and inverse products follow from~\eqref{s3:eq:targetpath}
and Lemma~\ref{s3:lem:mrad}. If $(a,b)\in\calD'$, then
$b^{-1}a^{-1}=(ab)^{-1}\in\G'$ by the inverse law on $K^{(2)}$.
Finally, suppose $(a,b),(b,c)\in\calD'$. Since
$(a,b,c)\in L^{(3)}\subset\calT$, both outer products exist
in $\G$ and
\[
 (ab,c)\in\calD'\ \Longleftrightarrow\
 (ab)c=a(bc)\in\G'\ \Longleftrightarrow\ (a,bc)\in\calD'.
\]
This proves strong associativity on $\G'\rightrightarrows V$.

Finally, let $\iota\colon A_{\G'}\to A|_V$ be the canonical bundle
identificvation $(0,v)\mapsto v$ over $\id_V$ at the units. For each
$g\in\G'_x$, applying right invariance~\eqref{s3:eq:right-invariance} to
$(g,g^{-1})\in\calD'$ and using $B(\tgt(g),0)=I_F$ give
\[
\omega_g=\omega_{\unit_{\tgt(g)}}\circ T_gR_{g^{-1}}
 =\iota_{\tgt(g)}\circ\omega_{\G',g}
\]
on $T_g\G'_x$. On each source fiber the two forms $\omega_x$
and $\omega_{\G',x}$ are morphisms by
Propositions~\ref{s3:prop:anchor-MC} and~\ref{s2:prop:LieFunctor},
respectively, with the former restricted to $T\G'_x$ and taking
values in $A|_V$. Since $\omega_{\G',\unit_x}$ is the identity,
Lemma~\ref{s2:lem:surjective-dg} proves that $\iota$ is a Lie
algebroid isomorphism.
\end{proof}

\section{Integration of morphisms}\label{s4:sec:morphisms}

We prove local Lie II for arbitrary local Banach-Lie groupoids
using source-adapted coordinates. The construction follows the
reconstruction method of~\cite[Theorem~2.4 and Corollary~3.17]{CMS20}.
We begin with the uniqueness needed both here and in
Section~\ref{s5:sec:integration}.

\begin{lemma}\label{s4:lem:unique}
Any two local morphism representatives integrating the same Lie
algebroid morphism agree as germs along the unit section. More
generally, if two local morphism representatives $\Phi_1,\Phi_2$ from
$\G\rightrightarrows M$ to $\calH\rightrightarrows N$ have induced
algebroid morphisms agreeing on an open neighborhood $O$ of $x\in M$,
then $\Phi_1$ and $\Phi_2$ agree on an open neighborhood of $\unit_x$
in $\G$.
\end{lemma}

\begin{proof}
Let $\phi$ over $f$ be the common restriction to $O$. In a
source-adapted chart at $\unit_x$, take a product neighborhood
$U\times D$ of $(x,0)$ with $U\subset O$ and $D$ a ball about zero,
on which both maps satisfy~\eqref{s2:eq:intertwine} and all targets
lie in $O$. For $g=(y,z)$ in this neighborhood set $g_t=(y,tz)$.
The curves $c_k(t)=\Phi_k(g_t)$ in $\calH_{f(y)}$ satisfy
\[
 c_k(0)=\unit_{f(y)},\qquad
 \omega_\calH(\dot c_k(t))
 =\phi\bigl(\omega_\G(\dot g_t)\bigr),\qquad 0\le t\le1.
\]
Lemma~\ref{s2:lem:reconstruction} gives $c_1(1)=c_2(1)$.
When $O=M$ the resulting neighborhoods cover the unit section.
\end{proof}

\subsection{Integration in local coordinates}

Consider local Banach-Lie groupoids $\G\rightrightarrows U$ and
$\calH\rightrightarrows V$ over base charts $U\subset E$ and
$V\subset\widetilde E$. Suppose they admit source-adapted charts along
their unit sections. The charts identify open neighborhoods of
$\unit_\G(U)$ and $\unit_\calH(V)$ with open subsets
$\Omega_\G\subset U\times F$ and $\Omega_\calH\subset V\times\widetilde F$
containing the respective zero sections. The target maps take values
in $U$ and $V$, respectively. Such charts exist near each unit, as in
the proof of Proposition~\ref{s2:prop:LieFunctor}. In these charts and
the induced algebroid trivializations, write $\tau_\G,\tau_\calH$ for
the target maps and $B_\G,B_\calH$ for the Maurer-Cartan operators.
By Proposition~\ref{s2:prop:LieFunctor},
these operators are smooth into $\GL(F)$ and $\GL(\widetilde F)$ and
equal the identity along the zero sections.

\begin{theorem}
\label{s4:thm:coordinate-morphisms}
Let $\G\rightrightarrows U$ and $\calH\rightrightarrows V$ admit
source-adapted charts along their unit sections as above. Every Lie
algebroid morphism $\phi\colon A_\G\to A_\calH$ over a smooth map
$f\colon U\to V$ integrates to a unique local morphism germ. There is a
representative $\Phi$ on an open neighborhood $S$ of the zero
section in $\Omega_\G$ such that $(x,tu)\in S$ for every
$(x,u)\in S$ and $0\le t\le1$, and
\begin{equation}\label{s4:eq:fullintertwine}
\omega_\calH\circ T\Phi|_{T^{\src}S}=\phi\circ\omega_\G|_{T^{\src}S}.
\end{equation}
\end{theorem}

\begin{proof}
Identify the chart domains $\Omega_\G$ and $\Omega_\calH$ with their
open images in $\G$ and $\calH$. Write $\phi(x,w)=(f(x),P(x)w)$ and
$g_t:=(x,tu)$ for $g=(x,u)$. Let
\[
R:=\{(x,u)\in\Omega_\G:(x,tu)\in\Omega_\G\text{ for all }t\in[0,1]\}.
\]
Compactness of $[0,1]$ makes $R$ an open neighborhood of
$U\times\{0\}$. For $g=(x,u)\in R$ put
\[
 \gamma_g(t)=\tau_\G(x,tu),\quad
 a_g(t)=B_\G(x,tu)u,\quad
 \alpha_g(t)=P(\gamma_g(t))a_g(t).
\]
Since $\omega_{\G,g_t}(\dot g_t)=(\gamma_g(t),a_g(t))$,
we have $\dot\gamma_g(t)=r(\gamma_g(t))a_g(t)$. By~\eqref{s2:eq:dg-anchor},
\[
\frac{\dd}{\dd t} f(\gamma_g(t))
 =\widetilde r(f(\gamma_g(t)))\alpha_g(t),
\]
where $\widetilde r$ denotes the anchor coefficient of $A_\calH$.
Consider the reconstruction equation
\begin{equation}\label{s4:eq:reconstruction}
\begin{cases}
\dot v_g(t)=B_\calH(f(x),v_g(t))^{-1}\alpha_g(t),\\
v_g(0)=0.
\end{cases}
\end{equation}
Its right-hand side is smooth on the open set
\[
\mathcal{O}:=\{(t,x,u,v)\in\R\times U\times F\times\widetilde F:
 (x,u)\in R,\ (x,tu)\in\Omega_\G,\ (f(x),v)\in\Omega_\calH\}.
\]
Let $S$ consist of the $g\in R$ for which the solution stays in
this domain throughout $[0,1]$. It contains the zero section, where
$v_g=0$. Smooth dependence on parameters and compactness of $[0,1]$
give an open set $S$ and a smooth map
\[
 \Phi\colon S\to\Omega_\calH,\qquad \Phi(x,u)=(f(x),v_g(1)).
\]
By $\rho_\calH\circ\omega_\calH=T\tgt_\calH|_{T^{\src}\calH}$,
the curves $\tau_\calH(f(x),v_g(t))$ and $f(\gamma_g(t))$ solve
$\dot y=\widetilde r(y)\alpha_g(t)$ with $y(0)=f(x)$. They
coincide, so $\Phi$ preserves targets as well as sources and units.

For $g\in S$ and $0\le\lambda\le1$,
$\alpha_{g_\lambda}(t)=\lambda\alpha_g(\lambda t)$.
Thus $v_g(\lambda t)$ solves~\eqref{s4:eq:reconstruction} for
$g_\lambda$ and stays in the chart for $0\le t\le1$. We obtain
$g_\lambda\in S$ and $\Phi(g_\lambda)=(f(x),v_g(\lambda))$.
In particular,
\begin{equation}\label{s4:eq:path-recon}
\omega_{\calH,\Phi(g_t)}\left(\frac{\dd}{\dd t}\Phi(g_t)\right)
 =\phi\left(\omega_{\G,g_t}(\dot g_t)\right)
 \qquad (t\in[0,1]).
\end{equation}

For $(x,u)\in S$ and $w\in F$, set
\[
 \Gamma(t,s)=(x,t(u+sw)),\qquad \Delta(t,s)=\Phi(\Gamma(t,s)).
\]
For $|s|$ small, $(x,u+sw)\in S$, so these maps are defined
for the full interval $0\le t\le1$. By
Proposition~\ref{s2:prop:LieFunctor}, the maps
\[
 \phi\circ\omega_{\G,x}\circ T\Gamma,\qquad
 \omega_{\calH,f(x)}\circ T\Delta
\]
are Lie algebroid morphisms over $f\circ\tgt_\G\circ\Gamma
=\tgt_\calH\circ\Delta$. They agree on $\partial_t$ by
\eqref{s4:eq:path-recon} and vanish on $\partial_s$ at $t=0$.
Applying Lemma~\ref{s2:lem:variation} and evaluating on $\partial_s$
at $(1,0)$ gives~\eqref{s4:eq:fullintertwine} on $(0,w)$.
At the units this yields $\Lie(\Phi)=\phi$.

For multiplicativity, take the pairs $(g,h)\in\calD_\G$ with
$g\in S$ satisfying, for all $t\in[0,1]$,
\[
 (g_t,h)\in\calD_\G,\qquad
 g_t,h,g_t h\in S,\qquad
 (\Phi(g_t),\Phi(h))\in\calD_\calH.
\]
These conditions define an open neighborhood $\calD_\Phi$ of the
diagonal unit pairs. Indeed, $\src_\G(g_t)=\src_\G(g)$, and
$\Phi$ preserves source and target, so the conditions are open in
$(t,g,h)$ wherever the indicated maps are defined. They hold along
$[0,1]$ at every diagonal unit pair, and the interval is compact.
For $(g,h)\in\calD_\Phi$, the curves
\[
 Z_1(t)=\Phi(g_t h),\qquad Z_2(t)=\Phi(g_t)\Phi(h)
\]
in $\calH_{f(\src_\G(h))}$ start at $\Phi(h)$. Equations
\eqref{s2:eq:mc-right} and~\eqref{s4:eq:fullintertwine} give
\[
 \omega_\calH(\dot Z_1(t))
 =\phi\bigl(\omega_\G(\dot g_t)\bigr)
 =\omega_\calH(\dot Z_2(t)).
\]
By Lemma~\ref{s2:lem:reconstruction}, $Z_1(1)=Z_2(1)$, proving
multiplicativity on $\calD_\Phi$.

Prservation of inversion on an $\inverse_\G$ invariant open neighborhood
of $\unit_\G(U)$ follows as noted after
Definition~\ref{s2:def:local-morphism}. Thus $\Phi$ is a
local morphism representative on $S$ with $\Lie(\Phi)=\phi$.
Uniqueness of its germ is Lemma~\ref{s4:lem:unique}.
\end{proof}

\subsection{Proof of the local Lie II theorem}

\begin{proof}[Proof of Theorem~\ref{s1:thm:lie-ii}]
Choose source-adapted charts at $\unit_x$ and $\unit_{f(x)}$
over base charts $U_x$ and $V_{f(x)}$ with
$f(U_x)\subset V_{f(x)}$. Apply
Theorem~\ref{s4:thm:coordinate-morphisms} to the restrictions of
$\G$ and $\calH$ to these base charts. We obtain a representative
from $\G|_{U_x}$ to $\calH$ integrating $\phi|_{U_x}$.

Since $M$ is paracompact, the open cover $(U_x)_{x\in M}$
admits a locally finite open refinement $(U_i)_{i\in I}$, and by the
shrinking lemma~\cite[Lemma~41.6]{Mun00} there is an open cover
$(V_i)_{i\in I}$ of $M$ with $\overline{V_i}\subset U_i$ for all
$i\in I$. Restricting the local representatives obtained above produces,
for each $i\in I$, a local morphism representative
$\Phi_i\colon S_i\to\calH$ integrating $\phi|_{U_i}$, where $S_i$ is an
open neighborhood of $\unit_\G(U_i)$ in
$\src_\G^{-1}(U_i)\cap\tgt_\G^{-1}(U_i)$. Applying
Lemma~\ref{s4:lem:unique} to the restrictions over $U_i\cap U_j$, we
obtain an open neighborhood $S_{ij}\subset S_i\cap S_j$ of
$\unit_\G(U_i\cap U_j)$ on which $\Phi_i=\Phi_j$.

For each $x\in M$, put $J_x:=\{i\in I:x\in\overline{V_i}\}$, which is
finite and nonempty with $x\in U_i$ for all $i\in J_x$.By local
finiteness of $(\overline{V_i})_{i\in I}$, the set
$N_x:=M\setminus\bigcup_{i\notin J_x}\overline{V_i}$ is an open
neighborhood of $x$ disjoint from all $\overline{V_i}$ with
$i\notin J_x$. Define the open neighborhood of $\unit_x$ in $\G$,
\[
L_x:=\src_\G^{-1}(N_x)\cap\bigcap_{i\in J_x}S_i
     \cap\bigcap_{i,j\in J_x,\ i\ne j}S_{ij},
\]
and set $S:=\bigcup_{x\in M}L_x$.for $g\in S$ put
$\Phi(g)=\Phi_i(g)$ whenever $\src_\G(g)\in V_i$.
Indeed, if $g\in L_x$, every such index belongs to $J_x$ by the
choice of $N_x$. Thus $g\in S_i$ for every such $i$ and
$g\in S_{ij}$ for any two distinct choices. It follows that $\Phi$
is well defined and agrees with $\Phi_i$ on
$S\cap\src_\G^{-1}(V_i)$.

These open sets cover $S$, so $\Phi$ is smooth, preserves sources,
targets and units, and has $\Lie(\Phi)=\phi$. For multiplication take
\[
\calD_\Phi:=\bigcup_{i\in I}\{(g,h)\in\calD_{\Phi_i}:
 g,h,gh\in S\cap\src_\G^{-1}(V_i)\}
\]
with each $\calD_{\Phi_i}$ viewed as an open subset of $\calD_\G$.
This is an open neighborhood of all diagonal unit pairs, and on
each member of the union multiplicativity holds by that of $\Phi_i$.
The observation following Definition~\ref{s2:def:local-morphism}
gives compatibility with inversion. Lemma~\ref{s4:lem:unique}
gives uniqueness.
\end{proof}

\subsection{Normal forms and comparison maps}

By uniqueness, integration commutes with identities, composition
and restriction wherever the integrating germs exist.
In particular, representatives $\Phi,\Psi$ integrating an
isomorphism and its inverse give mutually inverse diffeomorphisms
near the units. Indeed, if $\Psi\Phi=\id$ on $S_1$ and
$\Phi\Psi=\id$ on $S_2$ for open unit neighborhoods $S_1,S_2$,
restrict them to $S_1\cap\Phi^{-1}(S_2)$ and
$S_2\cap\Psi^{-1}(S_1)$, respectively.
By a \emph{coordinate realization} we mean a local groupoid
constructed in Section~\ref{s3:sec:coordinates} or its restriction
to an open subset of the base. Such a restriction retains a single
source-adapted chart. We take $R$ in the proof of
Theorem~\ref{s4:thm:coordinate-morphisms} in the restricted chart,
since a segment with both endpoints in the restricted chart may
leave it.

\begin{corollary}\label{s4:cor:normal}
Every local Banach-Lie groupoid $\G\rightrightarrows M$, after
restriction to a sufficiently small open neighborhood $V$ of any base
point $x_0\in M$, is isomorphic as a germ along $\unit(V)$ to a
coordinate realization of $\Lie(\G)|_V$, over $\id_V$ and inducing the
canonical identification of Lie algebroids.
\end{corollary}

\begin{proof}
Choose a source-adapted chart and the induced trivialization of
$\Lie(\G)$ near $\unit_{x_0}$. Construct a coordinate realization over
a smaller open neighborhood $V$ of $x_0$ by
Theorem~\ref{s3:thm:pointwise}, and restrict $\G$ to $V$ (shrinking the
source-adapted chart domain accordingly). Apply
Theorem~\ref{s4:thm:coordinate-morphisms} to the canonical Lie
algebroid isomorphism and its inverse. The resulting germs are
inverse to each other.
\end{proof}

In the direction from the coordinate realization to $\G$, the
isomorphism is given near the zero section by
$(x,u)\mapsto(x,z_{x,u}(1))$ in the chosen chart, where
\[
\begin{cases}
\dot z_{x,u}(t)=B_\G(x,z_{x,u}(t))^{-1}u,\\
z_{x,u}(0)=0.
\end{cases}
\]
This follows from~\eqref{s3:eq:radialB} and~\eqref{s4:eq:reconstruction}
for the canonical identification of algebroids.

We will use the following comparison maps in
Section~\ref{s5:sec:integration}.

\begin{corollary}
\label{s4:cor:canonical}
Let $\G_i$ and $\G_j$ be coordinate realizations of the same first-order
Banach-Lie algebroid $A$ over an open subset $O\subset M$, arising from two
trivializations, with canonical Lie algebroid isomorphisms
$\iota_i\colon\Lie(\G_i)\xrightarrow{\sim}A|_O$ and
$\iota_j\colon\Lie(\G_j)\xrightarrow{\sim}A|_O$ over $\id_O$. There
exist open neighborhoods of their zero sections over $O$ and a local
morphism representative $\Phi_{ij}$ between them that is a
diffeomorphism integrating $\iota_j^{-1}\circ\iota_i$ (that is,
$\id_{A|_O}$ under the canonical identifications), with inverse
$\Phi_{ji}$. For any three such realizations $\G_i,\G_j,\G_k$ over $O$,
\begin{equation}\label{s4:eq:3cocycle}
[\Phi_{jk}\circ\Phi_{ij}]=[\Phi_{ik}]
\end{equation}
as germs along the zero section over $O$.
\end{corollary}

\begin{proof}
Apply Theorem~\ref{s4:thm:coordinate-morphisms} to
$\iota_j^{-1}\circ\iota_i$ and its inverse, and restrict the
representatives as above. Both sides of~\eqref{s4:eq:3cocycle}
integrate $\iota_k^{-1}\circ\iota_i$, so the identity follows
from Lemma~\ref{s4:lem:unique}.
\end{proof}

\section{Integration over a paracompact base}\label{s5:sec:integration}

Let $M$ be paracompact. We take $A\to M$ to be first-order until
the proof of Corollary~\ref{s1:cor:integrability}.
We first glue the coordinate realizations on a possibly non-Hausdorff
manifold $Q_0$. The choice of a smaller open neighborhood of the
units will serve two purposes. It will separate distinct arrows and
allow each composable triple to be treated in a single chart.

\subsection{The quotient manifold}\label{s5:subsec:gluing}

We use the germ identity~\eqref{s4:eq:3cocycle} to construct a
quotient $Q$ and an atlas on an open subset $Q_0\subset Q$
containing the units.

By Theorem~\ref{s3:thm:pointwise}, every point of $M$ admits a chart and
trivialization domain carrying a coordinate realization. Since $M$ is
paracompact, this cover admits a locally finite open refinement
$(U_i)_{i\in I}$. Restricting the coordinate realizations to these open
sets gives local groupoids $\G_i\rightrightarrows U_i$
together with a canonical Lie algebroid isomorphism
$\iota_i\colon\Lie(\G_i)\xrightarrow{\sim}A|_{U_i}$ over $\id_{U_i}$.
By the shrinking lemma for paracompact Hausdorff
spaces~\cite[Lemma~41.6]{Mun00}, there exists an open cover
$(V_i)_{i\in I}$ of $M$ such that
$\overline{V_i}\subset U_i$.
In particular, the family $(\overline{V_i})_{i\in I}$ is locally finite.

For each unordered pair $\{i,j\}$ with $i\neq j$ and
$U_{ij}:=U_i\cap U_j\neq\varnothing$, restrict $\G_i$ and $\G_j$ to
$U_{ij}$, choose a comparison diffeomorphism
$\Phi_{ij}\colon\calW_{ij}\to\calW_{ji}$ by
Corollary~\ref{s4:cor:canonical}, and set
$\Phi_{ji}:=\Phi_{ij}^{-1}\colon\calW_{ji}\to\calW_{ij}$. For disjoint
base domains set $\calW_{ij}=\calW_{ji}=\varnothing$ and let $\Phi_{ij}$
and $\Phi_{ji}$ be the empty maps. For $i=j$, set $\calW_{ii}:=\G_i$
and $\Phi_{ii}:=\id_{\G_i}$. Thus, whenever $U_{ij}\neq\varnothing$, we
have
\begin{equation}\label{s5:eq:Fij}
\Phi_{ij}\colon\calW_{ij}\to\calW_{ji},\quad
\Phi_{ji}=\Phi_{ij}^{-1},\quad
\Phi_{ii}=\id_{\G_i}
\end{equation}
where $\calW_{ij}\subset\G_i|_{U_{ij}}$ is an open neighborhood of the
zero section over $U_{ij}$ (hence open in $\G_i$), and $\Phi_{ij}$ is a
local morphism representative preserving source and target and
integrating $\iota_j^{-1}\circ\iota_i$ over $U_{ij}$. For every
$z\in U_i\cap U_j\cap U_k$, Corollary~\ref{s4:cor:canonical} (together
with~\eqref{s5:eq:Fij} when indices coincide) gives the germ identity
\begin{equation}\label{s5:eq:germ-cocycle}
[\Phi_{jk}\circ\Phi_{ij}]_{0_z}=[\Phi_{ik}]_{0_z},
\end{equation}
meaning that $\Phi_{jk}\circ\Phi_{ij}$ and $\Phi_{ik}$ are defined and
equal on some open neighborhood of $0_z$ in $\G_i$.

Define
\begin{equation}\label{s5:eq:X}
X_i:=\{a\in\G_i:\src_i(a),\tgt_i(a)\in V_i\},\quad
X:=\coprod_{i\in I}X_i.
\end{equation}
For $a\in X_i$ and $b\in X_j$, write $a\leftrightarrow b$ if
$a\in\calW_{ij}$ and $b=\Phi_{ij}(a)\in X_j$. Because
$\Phi_{ii}=\id_{\G_i}$ and $\Phi_{ji}=\Phi_{ij}^{-1}$, the relation
$\leftrightarrow$ is reflexive and symmetric. Let $\sim$ denote the
equivalence relation on $X$ generated by $\leftrightarrow$, and let
$\pi\colon X\to Q:=X/\sim$ be the quotient map, where $Q$ carries the
quotient topology. Since source and target are preserved by each
$\Phi_{ij}$, they descend to continuous maps
$\src_Q,\tgt_Q\colon Q\to M$.

\begin{lemma}\label{s5:lem:satopen}
The quotient map $\pi\colon X\to Q$ is open.
\end{lemma}

\begin{proof}
Let $O\subset X$ be open. For any finite index sequence
$(i_0,\dots,i_n)$ ($n\ge 0$), define inductively $O_0:=O\cap X_{i_0}$
and $O_{k+1}:=\Phi_{i_k i_{k+1}}(O_k\cap\calW_{i_k i_{k+1}})\cap
X_{i_{k+1}}$ for $0\le k<n$. Since each $\Phi_{ij}$ is a diffeomorphism
between open subsets of $\G_i$ and $\G_j$, every $O_k$ is open in
$X_{i_k}$. The saturation $\pi^{-1}(\pi(O))$ is the union of all such
sets $O_n$ over all finite sequences $(i_0,\dots,i_n)$, hence is open
in $X$. Therefore $\pi(O)$ is open in $Q$.
\end{proof}

For each $x\in M$, set
\[
J_x:=\{i\in I:x\in\overline{V_i}\}.
\]
By local finiteness of $(\overline{V_i})_{i\in I}$, the set $J_x$ is
finite and nonempty. Choose an index $p=p(x)\in J_x$ with $x\in V_p$.
Since $S_x:=\bigcup_{j\notin J_x}\overline{V_j}$ is closed and
$x\notin S_x$, the set
\begin{equation}\label{s5:eq:N}
N_x:=(M\setminus S_x)\cap V_p\cap\bigcap_{i\in J_x}U_i
\end{equation}
is an open neighborhood of $x$ satisfying $N_x\cap V_j=\varnothing$ for
all $j\notin J_x$.

\begin{lemma}\label{s5:lem:strict}
For each $x\in M$ with $p=p(x)$, there exists an open neighborhood
$\calU_x\subset X_p$ of $0_x$ in $\G_p$ with the following properties.
We have $\src_p(\calU_x)\cup\tgt_p(\calU_x)\subset N_x$ and
$\calU_x\subset\calW_{pi}$ for every $i\in J_x$. Each restriction
$f_i:=\Phi_{pi}|_{\calU_x}$ is a diffeomorphism onto its open image in
$\G_i$. For all $i,j\in J_x$, we have $f_i(\calU_x)\subset\calW_{ij}$
and
\begin{equation}\label{s5:eq:strict}
\Phi_{ij}\circ f_i=f_j\qquad\text{on }\calU_x.
\end{equation}
\end{lemma}

\begin{proof}
For every pair $(i,j)\in J_x^2$, we have $x\in U_p\cap U_i\cap U_j$, so
by~\eqref{s5:eq:germ-cocycle} there is an open neighborhood of $0_x$ in
$\G_p$ on which $\Phi_{pi}$, $\Phi_{pj}$, and $\Phi_{ij}\circ\Phi_{pi}$
are defined and $\Phi_{ij}\circ\Phi_{pi}=\Phi_{pj}$. Intersecting these
neighborhoods over the finitely many pairs $(i,j)\in J_x^2$ together
with $\src_p^{-1}(N_x)\cap\tgt_p^{-1}(N_x)\subset X_p$ produces the
desired neighborhood $\calU_x$.
\end{proof}

\begin{theorem}\label{s5:thm:atlas}
For every $x\in M$,
\begin{equation}\label{s5:eq:satDx}
\pi^{-1}(\pi(\calU_x))
 =\coprod_{i\in J_x}(f_i(\calU_x)\cap X_i).
\end{equation}
The restriction $\pi|_{\calU_x}\colon\calU_x\to\pi(\calU_x)$ is a
homeomorphism onto an open subset of $Q$. The inverse maps
$\{(\pi|_{\calU_x})^{-1}\}_{x\in M}$ define smooth coordinate charts
(using the coordinates of the respective $\G_{p(x)}$) on the open subset
\begin{equation}\label{s5:eq:Q0}
Q_0:=\bigcup_{x\in M}\pi(\calU_x)\subset Q,
\end{equation}
which is a possibly non-Hausdorff smooth Banach manifold.
With this smooth structure, $\src_Q,\tgt_Q\colon Q_0\to M$ are
submersions, and $\unit_z:=\pi(0_z)$ defines an embedded unit section
$\unit\colon M\to Q_0$.
\end{theorem}

\begin{proof}
Fix $x\in M$, write $p=p(x)$, and consider any chain
$a=a_0\leftrightarrow a_1\leftrightarrow\cdots\leftrightarrow a_n$ with
$a\in\calU_x\subset X_p$ and $a_k\in X_{i_k}$ (so $i_0=p$). Every $a_k$
shares the source and target of $a$, both in $N_x\cap V_{i_k}$.
Thus $i_k\in J_x$ by~\eqref{s5:eq:N}. Starting from $a_0=f_p(a)=a$,
induction using~\eqref{s5:eq:strict} gives
\begin{equation}\label{s5:eq:chaininvariant}
a_k=f_{i_k}(a)\qquad (0\le k\le n),
\end{equation}
so $a_n\in f_{i_n}(\calU_x)\cap X_{i_n}$. Conversely, any
$b=f_i(a)\in f_i(\calU_x)\cap X_i$ with $a\in\calU_x$ and $i\in J_x$
satisfies $a\leftrightarrow b$, so $\pi(b)=\pi(a)\in\pi(\calU_x)$. This
proves~\eqref{s5:eq:satDx}.

A chain from $a\in\calU_x$ back to $X_p$ ends at $f_p(a)=a$.
Thus $\pi|_{\calU_x}$ is injective and, by
Lemma~\ref{s5:lem:satopen}, a homeomorphism onto an open subset
of $Q$. More generally, if $a\in\calU_x$, $b\in\calU_y$ and
$\pi(a)=\pi(b)$, a chain ending in $X_q$, $q=p(y)$, gives
$q\in J_x$ and $b=f_q(a)=\Phi_{pq}(a)$ by
\eqref{s5:eq:chaininvariant}. The transition maps are therefore
restrictions of the diffeomorphisms $\Phi_{pq}$.

In the chart $\pi|_{\calU_x}$, the maps $\src_Q$ and $\tgt_Q$ coincide
with $\src_p$ and $\tgt_p$, so they are submersions. Since the
comparison maps and their inverses preserve units,
$\unit_z=\pi(0_z^{(i)})$ is independent of the choice of $i$ with
$z\in V_i$, and every representative of a unit is a unit.
On the open neighborhood $\unit_p^{-1}(\calU_x)$ of $x$, this
section is represented by the zero section in the chart
$\pi|_{\calU_x}$. It is an embedding since $\src_Q\circ\unit=\id_M$.
\end{proof}

\subsection{Gluing the structure maps}

Fix $x\in M$ and use the notation $p=p(x)$, $J=J_x$, and $\calU_x$ from
Lemma~\ref{s5:lem:strict}. Denote the operations in $\G_i$ by $\mult_i$
and $\inverse_i$. By the local morphism property of $\Phi_{pi}$, for
each $i\in J$ there are open neighborhoods of $(0_x,0_x)$ in
$\calD_{\G_p}$ and of $0_x$ in $\G_p$ on which
\[
\Phi_{pi}(ab)=\Phi_{pi}(a)\Phi_{pi}(b),\quad
\Phi_{pi}(a^{-1})=\Phi_{pi}(a)^{-1}
\]
are defined and hold. By finiteness of $J$, we obtain open neighborhoods
$P_x$ of $(0_x,0_x)$ in $\G_p^{(2)}$ and $I_x$ of $0_x$ in $\G_p$ with
\begin{align*}
P_x&\subset\{(a,b)\in\calU_x^{(2)}\cap\calD_{\G_p}:ab\in\calU_x\},\\
I_x&\subset\{a\in\calU_x:a^{-1}\in\calU_x\},
\end{align*}
on which the respective identities hold for every $i\in J$. Replacing
$I_x$ by $I_x\cap\inverse_p^{-1}(I_x)$ makes it $\inverse_p$-invariant.

Let $H:=\bigcup_{x\in M}\pi(I_x)$, an open neighborhood of $\unit(M)$
in $Q_0$. On $H$ define $\inverse(\pi(a)):=\pi(a^{-1})$ for $a\in I_x$.
If $a\in I_x$, $b\in I_y$ and $\pi(a)=\pi(b)$, put $p=p(x)$
and $q=p(y)$. Theorem~\ref{s5:thm:atlas} gives $q\in J_x$
and $b=\Phi_{pq}(a)$. On $I_x$ this implies
$b^{-1}=\Phi_{pq}(a^{-1})$. As $a^{-1}\in I_x\subset X_p$
and $b^{-1}\in I_y\subset X_q$, these inverses are related by
a single step. Thus $\inverse\colon H\to H$ is well defined.
On each $\pi(I_x)$ it is a smooth involution interchanging source
and target and fixing the units.

For multiplication, the space $Q_0^{(2)}$ is a submanifold of $Q_0^2$
by the local submersion coordinates for $\src_Q$. Write
$\pi^{(2)}(a,b):=(\pi(a),\pi(b))$ and defin
\[
P:=\bigcup_{x\in M}\pi^{(2)}(P_x)\subset Q_0^{(2)}.
\]
The diffeomorphism $\pi|_{\calU_x}$ preserves source and target. Thus
$\pi^{(2)}|_{\calU_x^{(2)}}$ is a diffeomorphism onto an open subset of
$Q_0^{(2)}$. It follows that $P$ is open in $Q_0^{(2)}$ and contains
$(\unit_x,\unit_x)$ for every $x\in M$.
Define
$\mult(\pi(a),\pi(b)):=\pi(ab)$ for $(a,b)\in P_x$.
Suppose $(\widetilde a,\widetilde b)\in P_y$ represents the
same pair and put $p=p(x)$, $q=p(y)$. As before $q\in J_x$ and
$(\widetilde a,\widetilde b)=(\Phi_{pq}(a),\Phi_{pq}(b))$.
The choice of $P_x$ gives
$\widetilde a\widetilde b=\Phi_{pq}(ab)$. Both products belong to
the respective summands, since $ab\in\calU_x\subset X_p$ and
$\widetilde a\widetilde b\in\calU_y\subset X_q$. Hence
$ab\leftrightarrow\widetilde a\widetilde b$.
The resulting smooth map $\mult\colon P\to Q_0$ satisfies
$\src_Q(gh)=\src_Q(h)$ and $\tgt_Q(gh)=\tgt_Q(g)$.

For each $x\in M$, choose an $\inverse_p$-invariant open neighborhood
$L_x\subset I_x$ of $0_x$ such that
\begin{equation}\label{s5:eq:local-control}
\begin{gathered}
L_x^{(2)}\subset P_x,\quad
\mult_p(L_x^{(2)})\subset I_x,
\end{gathered}
\end{equation}
and such that for every $(a,b,c)\in L_x^{(3)}$,
\begin{equation}\label{s5:eq:local-control-three}
(a,b),(b,c),(ab,c),(a,bc)\in P_x.
\end{equation}
To see this we choose an open neighborhood
$L'_x\subset I_x$ of $0_x$ with $(L'_x)^{(2)}\subset
\{(a,b)\in P_x:ab\in I_x\}$. Next choose an open neighborhood
$L''_x\subset L'_x$ of $0_x$ with $(L''_x)^{(3)}\subset
\{(a,b,c)\in(L'_x)^{(3)}:(ab,c),(a,bc)\in P_x\}$. Finally set
$L_x:=L''_x\cap\inverse_p^{-1}(L''_x)$. Then
$K_x:=\pi(L_x)\subset H$ is an inversion-invariant open
neighborhood of $\unit_x$ in $Q_0$, Hausdorff since it is
homeomorphic to $L_x$.

\subsection{Proof of the local integration theorem}

It remains to choose a single neighborhood of all units on which every
composable pair or triple lies in one of the sets $K_x$.
We use the following topological lemma.

\begin{lemma}
\label{s5:lem:common-neighborhoods}
Let $Q$ be a topological space with continuous
maps $\src,\tgt\colon Q\to M$ and a continuous section
$\unit\colon M\to Q$ satisfying $\src\circ\unit=\tgt\circ\unit=\id_M$
over a paracompact Hausdorff space $M$. Let $H\subset Q$ be an open
neighborhood of $\unit(M)$ and let $K_x\subset H$ be open neighborhoods
of $\unit_x$ for $x\in M$. Then there is an open neighborhood
$B\subset H$ of $\unit(M)$ such that every composable pair or triple of
elements in $B$ lies in some single $K_x$.
\end{lemma}

\begin{proof}
Let $(U_i)_{i\in I}$ be a locally finite open refinement of the cover
$(\unit^{-1}(K_x))_{x\in M}$, with $\unit(U_i)\subset K_{x_i}$.
Apply the shrinking lemma~\cite[Lemma~41.6]{Mun00} three times to obtain
open covers
$(V_i^{(m)})_{i\in I}$ ($m=0,1,2$) of $M$ satisfying
\[
\overline{V_i^{(0)}}\subset V_i^{(1)}\subset
\overline{V_i^{(1)}}\subset V_i^{(2)}\subset
\overline{V_i^{(2)}}\subset U_i.
\]
Define a neighborhood of the diagonal in $M\times M$ by
\[
\Omega:=\bigcap_{i\in I,\,m=0,1}
\bigl(((M\setminus\overline{V_i^{(m)}})\times M)
\cup(M\times V_i^{(m+1)})\bigr).
\]
This intersection is open. By local finiteness of the closures,
each point has a neighborhood in the first coordinate on which
only finitely many factors impose a condition. Applying the same
argument to the source coordinate shows that
\[
B:=H\cap(\src,\tgt)^{-1}(\Omega)\cap
\bigcap_{i\in I}\bigl(K_{x_i}\cup
\src^{-1}(M\setminus\overline{V_i^{(2)}})\bigr)
\]
is open in $Q$. It contains $\unit(M)$, since
$\unit(\overline{V_i^{(2)}})\subset K_{x_i}$ and $\Omega$ contains the
diagonal.

For $(g,h,k)\in B^{(3)}$ choose $i$ with $\src(k)\in V_i^{(0)}$.
Since $(\src(k),\tgt(k))$ and $(\src(h),\tgt(h))$ belong to
$\Omega$, we have $\src(h)=\tgt(k)\in V_i^{(1)}$ and then
$\src(g)=\tgt(h)\in V_i^{(2)}$ 

\begin{figure}[htbp]
\centering
\begin{tikzpicture}[font=\small,>=stealth,inner sep=1.5pt]
 \node (a) at (0,0) {$\src(k)$};
 \node (b) at (4,0)  {$\tgt(k)=\src(h)$};
 \node (c) at (8,0) {$\tgt(h)=\src(g)$};
 \node (d) at (12,0) {$\tgt(g)$};
 \draw[->] (a) -- node[above] {$k$} (b) ;
 \draw[->] (b) -- node[above] 
 {$h$} (c);
 \draw[->] (c) -- node[above] {$g$} (d);
 \foreach \j/\x in {0/0,1/4,2/8}  
 {
   \node[rotate=-90] at (\x,-.51) {$\in$};
   \node at (\x,-1.07) {$V_i^{(\j)}$};
 }
 \node at (2,-1.07) {$\subset$};
 \node at (6,-1.07) {$\subset$};
\end{tikzpicture}
\end{figure}

All three sources therefore belong to
$\overline{V_i^{(2)}}$, so the last intersection defining $B$
places the three arrows in $K_{x_i}$. For a composable pair
only the first step is needd.
\end{proof}

\begin{proof}[completion of the proof of Theorem~\ref{s1:thm:intro-main}]
Apply Lemma~\ref{s5:lem:common-neighborhoods} to $Q_0$, $H$, and the
neighborhoods $K_x$ constructed above, and set
\[
W:=B\cap\inverse^{-1}(B).
\]
The set $W$ is an open, $\inverse$-invariant neighborhood of $\unit(M)$
in $Q_0$. For $(g,h)\in W^{(2)}\subset B^{(2)}$,
choose $x$ with $g,h\in K_x=\pi(L_x)$ by
Lemma~\ref{s5:lem:common-neighborhoods}. The lifts $a,b\in L_x$
are composable, so $(a,b)\in P_x$ by~\eqref{s5:eq:local-control}.
Thus $W^{(2)}\subset P$. We take as multiplication domain
\[
\calD_W:=\{(g,h)\in W^{(2)}:\mult(g,h)\in W\}.
\]
Then $\calD_W$ is open in $W^{(2)}$.

To see that $W$ is Hausdorff, take distinct $g,h\in W$.
If their sources differ, separate them by inverse images of disjoint
open sets in $M$. Otherwise $(g,h^{-1})\in W^{(2)}$, so
$g,h^{-1}$ belong to a common $K_x$. By inversion invariance
$g,h\in K_x\cap W$, a Hausdorff open subset of $W$.
The source and target restrict to submersions on $W$, with smooth
unit section and smooth inversion.

Next, fix $g\in W$. Each pair in
Definition~\ref{s2:def:local-groupoid}(iii) lies in $W^{(2)}$.
For each pair, choose $x\in M$ such that the pair belongs to
$K_x^{(2)}$. Set $p=p(x)$ and write $g=\pi(a)$ with $a\in L_x$
in the chosen chart.
By Theorem~\ref{s5:thm:atlas}, the representatives of
$\unit_{\src(g)}$ and $\unit_{\tgt(g)}$, when they occur in the pair,
are $\unit_{\src_p(a)}$ and $\unit_{\tgt_p(a)}$, respectively.
The representative of $g^{-1}$ in an inverse pair is $a^{-1}$,
since $L_x$ is $\inverse_p$-invariant and $\pi|_{\calU_x}$ is injective.
Computing the products in $\G_p$ gives
$g\unit_{\src(g)}=g=\unit_{\tgt(g)}g$, $g^{-1}g=\unit_{\src(g)}$, and
$gg^{-1}=\unit_{\tgt(g)}$. These products lie in $W$, so all four
pairs belong to $\calD_W$.

If $(g,h)\in\calD_W$, choose $x\in M$ with $g,h\in K_x$, and write
$g=\pi(a)$, $h=\pi(b)$ with $a,b\in L_x$. Since $L_x$ is
$\inverse_p$-invariant, $(b^{-1},a^{-1})\in L_x^{(2)}\subset P_x$.
Moreover $ab\in I_x$ by~\eqref{s5:eq:local-control}, so
$(gh)^{-1}=\pi((ab)^{-1})$. Since
$(ab)^{-1}=b^{-1}a^{-1}$ in $\G_p$, we obtain
\[
h^{-1}g^{-1}=\pi(b^{-1}a^{-1})=\pi((ab)^{-1})=(gh)^{-1}\in W.
\]
Hence $(h^{-1},g^{-1})\in\calD_W$, as required.

Suppose $(g,h),(h,k)\in\calD_W$. Choose a common $K_x$ for
$g,h,k$ by Lemma~\ref{s5:lem:common-neighborhoods} and write
$g=\pi(a)$, $h=\pi(b)$, $k=\pi(c)$ with $a,b,c\in L_x$.
By~\eqref{s5:eq:local-control-three},
\[
 (a,b),(b,c),(ab,c),(a,bc)\in P_x.
\]
Thus $(gh,k),(g,hk)\in P$ without requiring $ab,bc\in L_x$. Associativity in
$\G_{p(x)}$ gives
\[
 \mult(g,hk)=\pi(a(bc))=\pi((ab)c)=\mult(gh,k).
\]
Since $gh,hk\in W$, each outer pair belongs to $\calD_W$
exactly when this common value lies in $W$. This proves
\eqref{s2:eq:associativity} and completes the verification of
the local groupoid axioms.

It remains to identify $\Lie(W)$ with $A$. For each $x\in M$ put
$p=p(x)$, $\widehat D_x:=L_x\cap(\pi|_{\calU_x})^{-1}(W)$ and
$O_x:=\unit_p^{-1}(\widehat D_x)\subset N_x$, an open neighborhood of
$x$ in $M$. Set
\[
D_x:=\widehat D_x\cap\src_p^{-1}(O_x)\cap\tgt_p^{-1}(O_x).
\]
Then $D_x$ is an inversion 
invariant open neighborhood of the units in
$\G_p|_{O_x}$. The diffeomorphism $\Psi_x:=\pi|_{D_x}$ onto its open
image in $W|_{O_x}$ preserves source, target, units,and inversion. It
preserves multiplication on the open neighborhood
$\{(a,b)\in P_x:a,b,ab\in D_x\}$ of the pairs
$(\unit_p(z),\unit_p(z))$ with $z\in O_x$. Its image under
$\Psi_x\times\Psi_x$ is an open neighborhood of the pairs
$(\unit_z,\unit_z)$ with $z\in O_x$ in $\calD_W$, on which
$\Psi_x^{-1}$ preserves multiplication. Thus
$\Psi_x$ is a local morphism representative from
$\G_p|_{O_x}$ to $W|_{O_x}$ over $\id_{O_x}$ with inverse local
morphism representative $\Psi_x^{-1}$. By
Proposition~\ref{s2:prop:diff},
$\alpha_x:=\Lie(\Psi_x)\circ\iota_p^{-1}\colon
A|_{O_x}\xrightarrow{\sim}\Lie(W)|_{O_x}$ is a Lie algebroid
isomorphism over $\id_{O_x}$. On any overlap $O_x\cap O_y$ with
$q=p(y)$, Theorem~\ref{s5:thm:atlas} gives
$\Psi_y^{-1}\circ\Psi_x=\Phi_{pq}$ near the units over $O_x\cap O_y$.
Since $\Phi_{pq}$ integrates $\iota_q^{-1}\circ\iota_p$, the chain rule
gives $\Lie(\Psi_y)^{-1}\circ\Lie(\Psi_x)=\iota_q^{-1}\circ\iota_p$,
so $\alpha_x=\alpha_y$ on $O_x\cap O_y$. The local isomorphisms
$\alpha_x$ therefore define a global Lie algebroid isomorphism
$A\xrightarrow{\sim}\Lie(W)$ over $\id_M$.
\end{proof}

\subsection{Equivalence of categories}

\begin{proof}[Proof of Corollary~\ref{s1:cor:equiv}]
By Proposition~\ref{s2:prop:diff} and~\cite[Corollary~3.4]{Sha26},
differentiation defines a functor between the stated categories.
It is fully faithful by Theorem~\ref{s1:thm:lie-ii} and essentially
surjective by Theorem~\ref{s1:thm:intro-main}.
\end{proof}

In particular, if two local integrations of $A$ are equipped with
anchor- and bracket-preserving identifications of their Lie algebroids
with $A$, these identifications are Lie algebroid isomorphisms by the
coordinate morphism criterion. Local Lie II gives a
unique isomorphism germ compatible with those identifications, with
inverse obtained by integrating the inverse identification. Thus the
choices of charts, trivializations, and neighborhoods in the
construction do not affect the germ of the integration with its fixed
algebroid identification.

\begin{proof}[Proof of Corollary~\ref{s1:cor:integrability}]
Suppose there is a local Banach-Lie groupoid $W$ and an isomorphism as
in the statement. By Proposition~\ref{s2:prop:LieFunctor}, the bracket
of $\Lie(W)$ has the first-order representation. Transporting a local
trivialization of $A$ to $\Lie(W)$ gives the same coefficient maps for
$A$, since the isomorphism preserves the anchor and bracket.
Thus $A$ is first-order. Conversely, if $A$ is first-order,
Theorem~\ref{s1:thm:intro-main} gives a local integration with a Lie
algebroid isomorphism over $\id_M$. This isomorphism preserves the
anchor and bracket by the coordinate morphism
criterion~\eqref{s2:eq:dg-anchor}-\eqref{s2:eq:dg-bracket}.
\end{proof}

\begin{samepage}
\subsection{The case of Banach-Lie algebras}

Over a point we recover the classical local Lie theory of Banach-Lie
algebras~\cite[Examples~IV.2.4(a) and Remark~IV.2.5]{Nee06}.
A first-order Banach-Lie algebroid over a point is a Banach-Lie
algebra, and its morphisms are precisely the continuous Lie algebra
homomorphisms. Local Banach-Lie groupoids over a point are local
Banach-Lie groups in the sense of Definition~\ref{s2:def:local-groupoid}.
Since the integration in Theorem~\ref{s1:thm:intro-main} has the same
base as the algebroid, Corollary~\ref{s1:cor:equiv} restricts to the
following equivalence.
\end{samepage}

\begin{corollary}
\label{s5:cor:lie-algebras}
Let $\mathsf{LocLieGrp}_{\mathrm{Ban}}$ denote the category of local
Banach-Lie groups with morphism germs at the identity, and let
$\mathsf{LieAlg}_{\mathrm{Ban}}$ denote the category of Banach-Lie
algebras with continuous Lie algebra homomorphisms. The differentiation
functor
$\Lie\colon\mathsf{LocLieGrp}_{\mathrm{Ban}}
\to\mathsf{LieAlg}_{\mathrm{Ban}}$
is an equivalence of categories. In particular every Banach-Lie
algebra admits a local Banach-Lie group integration.
\end{corollary}

In this case, writing $\mathfrak g$ for the Banach-Lie algebra and
$\operatorname{ad}_u(v)=[u,v]$, we have $r=0$ and $C(u,v)=[u,v]$.
Equation~\eqref{s3:eq:BtODE} reduces to
\[
\begin{cases}
\dot B_t(u)=I_{\mathfrak g}-\operatorname{ad}_u\circ B_t(u),\\
B_0(u)=0.
\end{cases}
\]
Its solution at time one is $B(u)=\int_0^1 e^{-t\operatorname{ad}_u}d t$. For $u,v$ sufficiently close to zero, the multiplication constructed
in Section~\ref{s3:sec:coordinates} is $u*v=z(1)$, where
\[
\begin{cases}
\dot z(t)=B(z(t))^{-1}u,\\
z(0)=v.
\end{cases}
\]
In the notation of~\cite[Examples~IV.2.4(a)]{Nee06}, $f_v$ preserves
the form $B$ and sends $0$ to $v$. Since $B(tu)u=u$, the curve
$t\mapsto f_v(tu)$ solves the displayed equation. Thus
$u*v=f_v(u)$, with the order of the factors reversed comparing to
\cite{Nee06} because we use rightinvariant vector fields.

\end{document}